\documentclass[12pt]{article}
\usepackage{setspace}
\usepackage[utf8]{inputenc}
\usepackage[all]{xy}
\usepackage{amsthm, amsmath, amssymb, enumerate,graphicx}
\usepackage{microtype}
\usepackage{fullpage}
\usepackage{tikz-cd}
\usepackage{mathtools}
\usepackage{colonequals}
\usepackage{enumitem}
\usepackage{mathrsfs}
\usepackage[colorlinks=true,citecolor=blue,backref=page]{hyperref}

\begin{document}
\begin{spacing}{1.25}

\title{\textbf{Cohomological Lyapunov multipliers and the dynamical Mordell--Lang problem in positive characteristic}}
\author{Guoquan Gao\quad and\quad She Yang}
\date{}
\maketitle

\begin{abstract}
The original statement of the dynamical Mordell--Lang conjecture in characteristic 0 no longer holds in positive characteristic. We propose a geometric version of the positive characteristic DML conjecture using cohomological Lyapunov multipliers, and verify it for semi-abelian varieties. Let $G$ be a semi-abelian variety over an algebraically closed field $K$ of characteristic $p>0$. For a dominant morphism $f$ from $G$ to itself, we prove that the return sets of orbits into closed subsets are finite unions of arithmetic progressions if at most 1 cohomological Lyapunov multiplier of $f$ is a rational power of $p$. Moreover, we prove a result which amounts to saying that all the multipliers of ``primitive counterexamples" involving semi-abelian varieties are rational powers of $p$.

We collect the counterexamples, either known or constructed by new mechanisms, about the $p$DML problem in order to show that they nicely align with (the opposite of) our conjecture. Combining these mechanisms, we provide a striking example of the $p$DML problem with return set $\{p^a+p^{p^a}\mid a\in\mathbb{N}\}$ in the appendix.
\end{abstract}

\newcommand\MSC[1]{\textbf{MSC(2020)}: #1}
\MSC{Primary: 37P55; Secondary: 11G10.}

\theoremstyle{plain}
\newtheorem{thm}{Theorem}[section]
\newtheorem{theorem}[thm]{Theorem}
\newtheorem{cor}[thm]{Corollary}
\newtheorem{corollary}[thm]{Corollary}
\newtheorem{lem}[thm]{Lemma}
\newtheorem{lemma}[thm]{Lemma}
\newtheorem{pro}[thm]{Proposition}
\newtheorem{proposition}[thm]{Proposition}
\newtheorem{prop}[thm]{Proposition}
\newtheorem{definition}[thm]{Definition}
\newtheorem{assumption}[thm]{Assumption}
\newtheorem{conjecture}[thm]{Conjecture}
\newtheorem{sublemma}[thm]{Sublemma}

\theoremstyle{remark}
\newtheorem{remark}[thm]{Remark}
\newtheorem{example}[thm]{Example}
\newtheorem{remarks}[thm]{Remarks}
\newtheorem{problem}[thm]{Problem}
\newtheorem{exercise}[thm]{Exercise}
\newtheorem{situation}[thm]{Situation}
\newtheorem{question}[thm]{Question}

\numberwithin{equation}{subsection}

\newcommand{\ZZ}{\mathbb{Z}}
\newcommand{\CC}{\mathbb{C}}
\newcommand{\QQ}{\mathbb{Q}}
\newcommand{\RR}{\mathbb{R}}
\newcommand{\HH}{\mathcal{H}}     

\newcommand{\ad}{\mathrm{ad}}            
\newcommand{\NT}{\mathrm{NT}}
\newcommand{\nonsplit}{\mathrm{nonsplit}}
\newcommand{\Pet}{\mathrm{Pet}}
\newcommand{\Fal}{\mathrm{Fal}}

\newcommand{\cs}{{\mathrm{cs}}}

\newcommand{\ZZn}{\mathbb{Z}[1/n]}
\newcommand{\ZZN}{\mathbb{Z}[1/N]}

\newcommand{\pair}[1]{\langle {#1} \rangle}
\newcommand{\wpair}[1]{\left\{{#1}\right\}}
\newcommand{\wh}{\widehat}
\newcommand{\wt}{\widetilde}

\newcommand\Spf{\mathrm{Spf}}

\newcommand{\lra}{{\longrightarrow}}

\newcommand{\matrixx}[4]
{\left( \begin{array}{cc}
  #1 &  #2  \\
  #3 &  #4  \\
 \end{array}\right)}        


\newcommand{\BA}{{\mathbb {A}}}
\newcommand{\BB}{{\mathbb {B}}}
\newcommand{\BC}{{\mathbb {C}}}
\newcommand{\BD}{{\mathbb {D}}}
\newcommand{\BE}{{\mathbb {E}}}
\newcommand{\BF}{{\mathbb {F}}}
\newcommand{\BG}{{\mathbb {G}}}
\newcommand{\BH}{{\mathbb {H}}}
\newcommand{\BI}{{\mathbb {I}}}
\newcommand{\BJ}{{\mathbb {J}}}
\newcommand{\BK}{{\mathbb {K}}}
\newcommand{\BL}{{\mathbb {L}}}
\newcommand{\BM}{{\mathbb {M}}}
\newcommand{\BN}{{\mathbb {N}}}
\newcommand{\BO}{{\mathbb {O}}}
\newcommand{\BP}{{\mathbb {P}}}
\newcommand{\BQ}{{\mathbb {Q}}}
\newcommand{\BR}{{\mathbb {R}}}
\newcommand{\BS}{{\mathbb {S}}}
\newcommand{\BT}{{\mathbb {T}}}
\newcommand{\BU}{{\mathbb {U}}}
\newcommand{\BV}{{\mathbb {V}}}
\newcommand{\BW}{{\mathbb {W}}}
\newcommand{\BX}{{\mathbb {X}}}
\newcommand{\BY}{{\mathbb {Y}}}
\newcommand{\BZ}{{\mathbb {Z}}}

\newcommand{\CA}{{\mathcal {A}}}
\newcommand{\CB}{{\mathcal {B}}}
\newcommand{\CD}{{\mathcal{D}}}
\newcommand{\CE}{{\mathcal {E}}}
\newcommand{\CF}{{\mathcal {F}}}
\newcommand{\CG}{{\mathcal {G}}}
\newcommand{\CH}{{\mathcal {H}}}
\newcommand{\CI}{{\mathcal {I}}}
\newcommand{\CJ}{{\mathcal {J}}}
\newcommand{\CK}{{\mathcal {K}}}
\newcommand{\CL}{{\mathcal {L}}}
\newcommand{\CM}{{\mathcal {M}}}
\newcommand{\CN}{{\mathcal {N}}}
\newcommand{\CO}{{\mathcal {O}}}
\newcommand{\CP}{{\mathcal {P}}}
\newcommand{\CQ}{{\mathcal {Q}}}
\newcommand{\CR }{{\mathcal {R}}}
\newcommand{\CS}{{\mathcal {S}}}
\newcommand{\CT}{{\mathcal {T}}}
\newcommand{\CU}{{\mathcal {U}}}
\newcommand{\CV}{{\mathcal {V}}}
\newcommand{\CW}{{\mathcal {W}}}
\newcommand{\CX}{{\mathcal {X}}}
\newcommand{\CY}{{\mathcal {Y}}}
\newcommand{\CZ}{{\mathcal {Z}}}

\newcommand{\ab}{{\mathrm{ab}}}
\newcommand{\Ad}{{\mathrm{Ad}}}
\newcommand{\an}{{\mathrm{an}}}
\newcommand{\Aut}{{\mathrm{Aut}}}

\newcommand{\Br}{{\mathrm{Br}}}
\newcommand{\bs}{\backslash}
\newcommand{\bbs}{\|\cdot\|}

\newcommand{\cod}{{\mathrm{cod}}}
\newcommand{\cont}{{\mathrm{cont}}}
\newcommand{\cl}{{\mathrm{cl}}}
\newcommand{\criso}{{\mathrm{criso}}}

\newcommand{\dR}{{\mathrm{dR}}}
\newcommand{\disc}{{\mathrm{disc}}}
\newcommand{\Div}{{\mathrm{Div}}}
\renewcommand{\div}{{\mathrm{div}}}

\newcommand{\Eis}{{\mathrm{Eis}}}
\newcommand{\End}{{\mathrm{End}}}

\newcommand{\Frob}{{\mathrm{Frob}}}

\newcommand{\Gal}{{\mathrm{Gal}}}
\newcommand{\GL}{{\mathrm{GL}}}
\newcommand{\GO}{{\mathrm{GO}}}
\newcommand{\GSO}{{\mathrm{GSO}}}
\newcommand{\GSp}{{\mathrm{GSp}}}
\newcommand{\GSpin}{{\mathrm{GSpin}}}
\newcommand{\GU}{{\mathrm{GU}}}
\newcommand{\BGU}{{\mathbb{GU}}}

\newcommand{\Hom}{{\mathrm{Hom}}}
\newcommand{\Hol}{{\mathrm{Hol}}}
\newcommand{\HC}{{\mathrm{HC}}}

\renewcommand{\Im}{{\mathrm{Im}}}
\newcommand{\Ind}{{\mathrm{Ind}}}
\newcommand{\inv}{{\mathrm{inv}}}
\newcommand{\Isom}{{\mathrm{Isom}}}

\newcommand{\Jac}{{\mathrm{Jac}}}
\newcommand{\JL}{{\mathrm{JL}}}

\newcommand{\Ker}{{\mathrm{Ker}}}
\newcommand{\KS}{{\mathrm{KS}}}

\newcommand{\Lie}{{\mathrm{Lie}}}

\newcommand{\new}{{\mathrm{new}}}
\newcommand{\NS}{{\mathrm{NS}}}

\newcommand{\ord}{{\mathrm{ord}}}
\newcommand{\ol}{\overline}

\newcommand{\rank}{{\mathrm{rank}}}

\newcommand{\PGL}{{\mathrm{PGL}}}
\newcommand{\PSL}{{\mathrm{PSL}}}
\newcommand{\Pic}{\mathrm{Pic}}
\newcommand{\Prep}{\mathrm{Prep}}
\newcommand{\Proj}{\mathrm{Proj}}

\newcommand{\Picc}{\mathcal{P}ic}

\renewcommand{\Re}{{\mathrm{Re}}}
\newcommand{\red}{{\mathrm{red}}}
\newcommand{\sm}{{\mathrm{sm}}}
\newcommand{\sing}{{\mathrm{sing}}}
\newcommand{\reg}{{\mathrm{reg}}}

\newcommand{\tor}{{\mathrm{tor}}}
\newcommand{\tr}{{\mathrm{tr}}}

\newcommand{\ur}{{\mathrm{ur}}}

\newcommand{\vol}{{\mathrm{vol}}}

\newcommand{\ds}{\displaystyle}

\setlist[enumerate,1]{label=(\roman*)}
\setlist[enumerate,2]{label=(\alph*)}

\tableofcontents

\section{Introduction}\label{1}
\noindent In this article, we work over an algebraically closed field $K$. Unless otherwise stated, all varieties and maps are defined over $K$. By a \emph{variety} we mean an integral, separated $K$-scheme of finite type. For a variety $X$ and a subfield $k\subseteq K$, we say that $X$ is \emph{defined over $k$} if $X$ is isomorphic to the base change of a $k$-variety to $K$. For a dominant rational self-map $f\colon X\dashrightarrow X$ of a variety $X$ and an integer $n\geq0$, denote by $f^{n}\colon X\dashrightarrow X$ the $n$-th iterate of $f$. Write $\BN=\{n\in\BZ\mid n\geq0\}$ and $\BN^{*}=\{n\in\BZ\mid n>0\}$. An \emph{arithmetic progression} is a set of the form $\{mk+l\mid k\in\BN\}$ for some $m,l\in\BN$.

The dynamical Mordell--Lang conjecture is one of the central problems in arithmetic dynamics. It was proposed by Ghioca and Tucker \cite{MR2521481}, and states as follows.

\begin{conjecture}[Dynamical Mordell--Lang conjecture]\label{dml}
Suppose $\mathrm{char}(K)=0$. Let $X$ be a variety and let $f\colon X\to X$ be a dominant morphism. Let $V$ be a closed subset of $X$ and let $x_{0}\in X(K)$ be a point. Then the return set $\{n\in\BN\mid f^{n}(x_{0})\in V\}$ is a finite union of arithmetic progressions.
\end{conjecture}

Two notable known cases of this conjecture are as follows.
\begin{enumerate}
\item
The conjecture holds if $X$ is quasi-projective and $f$ is \'etale. See \cite{BJ} and \cite[Theorem 1.3]{BGT}.
\item
The conjecture holds if $X$ is the affine plane. See \cite{MR3758955} and \cite[Theorem 4]{arXiv2307.05885}.
\end{enumerate}

One may consult \cite{MR3468757, arXiv2307.05885} and the references therein for other known results.

Conjecture \ref{dml} is false in positive characteristic. Indeed, various counterexamples have been given successively in \cite{Der}, \cite[Section 5]{MR4903127}, and \cite[Section 5]{arXiv2504.01563v2}. This situation leads to the following two natural questions, as stated in \cite[Section 4]{arXiv2307.05885}.

\begin{enumerate}
\item
In characteristic $p>0$, can one describe the return sets?
\item
Under what conditions is the return set still a finite union of arithmetic progressions?
\end{enumerate}

For question (i), the answer is expected to be a sort of ``$p$-set". Through the works \cite{Der,Ghi19,MR4223436,MR4903127,arXiv2504.01563v2}, many interesting examples are discovered and hence the meaning of $p$-sets is gradually expanding. To our knowledge, the latest version is \cite[Question 5.9]{arXiv2504.01563v2}, but we will negatively answer that question in the appendix of this article by combining the mechanisms in \S\ref{fanli}. The interested reader may refer to these references for more information about this topic.

This article mainly pays attention to question (ii). Some partial results in this direction have been gained. See \cite{Nel}, \cite[Theorem 1.4--1.5]{MR4565945}, and \cite{MR4745748,arXiv2504.01563v2,arXiv2504.02295v1}. A folklore philosophy is that the counterexamples of Conjecture \ref{dml} in positive characteristic come from algebraic groups, while no systematic conjecture has been made. In this work, we aim to propose a conjectural sufficient (but by no means necessary) condition which has a more dynamical flavor in terms of the \emph{cohomological Lyapunov multipliers} of $f$. This approach is motivated from \cite[Theorem 1.1]{arXiv2504.01563v2}, and is justified by the following observation: in all known counterexamples, the morphism $f$ has at least two --- or even all if it is ``primitive" --- cohomological Lyapunov multipliers that are rational powers of the characteristic $p$. See our collection in \S\ref{fanli}.

Before stating our conjecture, we recall the relevant definitions and first properties.

\medskip

\noindent\textbf{Cohomological Lyapunov multipliers}\medskip

\noindent Let $X$ be a variety of dimension $d$. Let $f\colon X\dashrightarrow X$ be a dominant rational self-map. Assume first that $X$ is projective. Fix a big and nef (e.g. ample) line bundle $L$ on $X$. For each integer $1\leq i\leq d$, define the $i$-th degree of $f$ as the positive integer
$$
\deg_{i,L}(f)\colonequals (\pi_{2}^{*}L^{i}\cdot\pi_{1}^{*}L^{d-i}),
$$
where $\pi_{1}$ and $\pi_{2}$ denote the projections from the graph of $f$ onto the first and second factors, respectively. The limit
$$
\lambda_{i}(f)\colonequals \lim\limits_{n\to\infty}(\deg_{i,L}(f^{n}))^{1/n}
$$
exists and is independent of the choice of $L$. It is called the $i$-th \emph{dynamical degree} of $f$. Moreover, $\lambda_{i}(f)$ are birational invariants, i.e. their values remain the same on every birational model. Please see \cite{DS05,MR4133708, MR4048444} for the reference.

Now consider a general variety $X$. Let $X'$ be a projective model of $X$, i.e. a projective variety birational to $X$. Then $f$ induces a dominant rational self-map of $X'$, and we define $\lambda_{i}(f)$ as the $i$-th dynamical degree of this rational map on $X'$. This definition is independent of the choice of $X'$ by the birational invariance above.

By definition, we know every $\lambda_{i}(f)\geq1$ and $\lambda_0(f)=1$. According to the Hodge index theorem, the dynamical degrees are \emph{log-concave}, that is, the sequence $\{\lambda_{i}(f)\}_{0\leq i\leq d}$ satisfies $\lambda_{i}(f)^{2}\geq \lambda_{i-1}(f)\lambda_{i+1}(f)$ for all $1\leq i\leq d-1$.

For each integer $1\leq i\leq d$, the $i$-th \emph{cohomological Lyapunov multiplier} of $f$ is defined as
\begin{align}\label{mu}
\mu_{i}(f)\colonequals \frac{\lambda_{i}(f)}{\lambda_{i-1}(f)}.
\end{align}
We have $\mu_{1}(f)\geq\mu_{2}(f)\geq\dots\geq\mu_{d}(f)>0$ by the log-concavity of $\lambda_{i}(f)$ above.

\medskip

Now we can state our conjecture. From now on, we let our base field $K$ have characteristic $p>0$.

\begin{conjecture}\label{multiplier-pdml}
Let $X$ be a variety and let $f\colon X\to X$ be a dominant morphism. If at most 1 of the cohomological Lyapunov multipliers of $f$ is a rational power of $p$, then every dense orbit of $f$ is \emph{generic}. More precisely, for every point $x_{0}\in X(K)$ such that the orbit $O_{f}(x_{0})$ is Zariski dense in $X$ and for every proper closed subset $V$ of $X$, the return set $\{n\in\BN\mid f^{n}(x_{0})\in V\}$ is finite.
\end{conjecture}

\begin{remark}\leavevmode
\begin{enumerate}
\item
The conclusion is equivalent to saying that Conjecture \ref{dml} holds for dense orbits, as no infinite arithmetic progression can appear in the return set of a dense orbit.

\item
If the orbit $O_{f}(x_{0})$ is not dense, then we may reduce the problem to a certain subsystem of $f$. However, there is no direct relation between the cohomological Lyapunov multipliers of $f$ and those of its subsystems, hence the necessity of the density assumption.

\item
Consider a factor (see \S\ref{subsec:relative} for the definition) of a dynamical system. According to the relative dynamical degree formula Theorem \ref{rddf}, the multi-set of cohomological Lyapunov multipliers of the factor is a sub-multi-set of that of the whole system. This coincides with the (not quite rigorous) feeling that a dynamical system should be a counterexample of Conjecture \ref{dml} if it has a factor which is a counterexample.

\item
The classical Example \ref{2-1} shows that the ``at most 1" condition is optimal. Our obscure feeling about this is that one multiplier can only control one dimension, but we need at least two dimensions to construct counterexamples.
\end{enumerate}
\end{remark}

In \cite[Theorem 1.1]{arXiv2504.01563v2}, the authors proved Conjecture \ref{multiplier-pdml} when $X$ is projective, $V$ is a curve, and none of the cohomological Lyapunov multipliers of $f$ belongs to $\{a^{1/n}\mid a,n\in\BN^{*}\}$. But according to the examples in \S\ref{fanli}, we feel that rational powers of the characteristic $p$ play the key role.

In this article, we prove that Conjecture \ref{multiplier-pdml} holds when $X$ is a semi-abelian variety. We use the following convention for regular self-maps of semi-abelian varieties. An \emph{endomorphism} of a semi-abelian variety sends $0$ to $0$, i.e. it is an algebraic group homomorphism. For general regular self-maps of semi-abelian varieties, we shall just call them ``morphisms".

\begin{theorem}\label{main}
Let $G$ be a semi-abelian variety and let $f\colon G\to G$ be a dominant morphism. If there is at most one $1\leq i\leq\dim G$ such that $\mu_{i}(f)$ is a rational power of $p$, then for every point $x_{0}\in G(K)$ and every closed subset $V$ of $G$, the return set $\{n\in\BN\mid f^{n}(x_{0})\in V\}$ is a finite union of arithmetic progressions.
\end{theorem}

\begin{remark}\leavevmode
\begin{enumerate}
\item
According to Corollary \ref{multset}, every $\mu_i(f)$ is an algebraic integer. Therefore, they are only possible to be nonnegative rational powers of $p$.

\item
Contrary to the general setting of Conjecture \ref{multiplier-pdml}, here we do \emph{not} need to assume the density of the orbit.
\end{enumerate}
\end{remark}

We describe the proof strategy of Theorem \ref{main}.

The common way to deal with the $p$DML problem for semi-abelian varieties is as follows. Firstly, we use Hrushovski's Theorem \ref{Hrupml} to reduce to the isotrivial case. Then, by using Moosa--Scanlon's Theorem \ref{MSpml}, we reduce the problem to solving a system of polynomial-exponential equations. Such a strategy has been used in the works \cite{Ghi19,MR4223436,MR4903127}. However, completely solving such polynomial-exponential equations is seemingly out of reach and hence we can only gain partial results about the $p$DML problem.

In this work, we first notice that the multipliers $\mu_i(f)$ are related to the moduli of roots of the eigenpolynomial of $f$. This connects the information of multipliers with the routine procedure described above. In particular, if no multiplier is a rational power of $p$, then the polynomial-exponential equations can be solved by using Laurent's Theorem \ref{laurentthm} and hence the proof is easily accomplished. We feel satisfied that in this sense, Conjecture \ref{multiplier-pdml} also fits with the procedure of solving polynomial-exponential equations very well.

However, if there exists a multiplier which is a rational power of $p$ (in particular, if it is $1$), then the above argument fails. Indeed, roughly speaking, that possible multiplier with value $1$, together with the translation part of $f$, give a root $1$ of the minimal polynomial of $f$ with multiplicity $2$. Hence we cannot deduce the required statement only from the polynomial-exponential equations, which makes the result more interesting. To deal with this case, we make good use of the polynomial-exponential equations, extract information from them, but shall still remember that we are considering the intersection of an orbit with a closed subset instead of ``a linear recurrence sequence of points with an $F$-normal set (Definition \ref{Fset})".

\medskip

Our method can also deduce the following result, which amounts to saying that the cohomological Lyapunov multipliers of primitive counterexamples are all rational powers of $p$.

\begin{theorem}\label{benyuan}
Let $G$ be a semi-abelian variety and let $f\colon G\to G$ be a dominant morphism. Let $V\subseteq G$ be a positive dimensional irreducible closed subset such that the translation stabilizer ${\rm Stab}_{G}(V)=\{a\in G(K)\mid a+V=V\}$ is a finite set. Suppose $\alpha\in G(K)$ satisfies that the orbit $O_{f}(\alpha)$ is Zariski dense in $G$ and the intersection $O_{f}(\alpha)\cap V$ is Zariski dense in $V$. Then $\mu_{i}(f)$ is a rational power of $p$ for every $1\leq i\leq\dim G$.
\end{theorem}

\medskip

At the end of Introduction, we discuss the structure of this paper.

In \S\ref{section2}, we do some preparations. We calculate the cohomological Lyapunov multipliers for dynamical systems on semi-abelian varieties. Also, we recall some knowledge of polynomial-exponential equations and the positive characteristic Mordell--Lang conjecture, and prove some technical lemmas that will be used later in the proof.

In \S\ref{fanli}, we collect the counterexamples of the $p$DML problem, either known or constructed by new mechanisms, to illustrate that they fit with Conjecture \ref{multiplier-pdml} quite well. In particular, in part 2 of subsection \ref{newmech}, we find a new mechanism of constructing counterexamples by the Frobenius, which seems to be quite interesting.

In \S\ref{section4} and \S\ref{section5}, we prove Theorem \ref{main} and Theorem \ref{benyuan}, respectively. Finally, in the appendix, we provide an example of the $p$DML problem with return set $\{p^a+p^{p^a}\mid a\in\mathbb{N}\}$ by combining the mechanisms in \S\ref{fanli}.

\section{Preparations}\label{section2}

\subsection{The relative dynamical degree formula}\label{subsec:relative}

\noindent We defined in \S\ref{1} the dynamical degrees $\lambda_{i}(f)$ and the cohomological Lyapunov multipliers $\mu_{i}(f)$ for a dominant rational self-map $f\colon X\dashrightarrow X$. In this subsection, we recall their relative version and give the relative dynamical degree formula, which will be used in the next subsection. This formula was proved by Dang \cite[Theorem 4]{Dang} and Truong \cite[Theorem 1.3]{MR4048444} in the form (\ref{relatif}) below. See also \cite[Theorem 4.5]{AX}. We will use an elementary argument to derive a form involving only the cohomological Lyapunov multipliers. \medskip\medskip

\noindent\textbf{Relative dynamical degrees}\medskip

\noindent Let $X$ and $Y$ be projective varieties. Let $f\colon X\dashrightarrow X$ and $g\colon Y\dashrightarrow Y$ be dominant rational self-maps, and let $p\colon X\to Y$ be a dominant morphism such that the diagram
 \begin{displaymath}
 \xymatrix{
 X\ar@{.>}[r]^{f}\ar[d]_{p} & X\ar[d]^{p}\\
 Y\ar@{.>}[r]^{g} & Y
 }
\end{displaymath}
commutes. In this situation, we say that $(Y,g)$ is a \emph{factor} of $(X,f)$. (For arbitrary varieties $X,Y$ and a dominant rational map $p\colon X\dashrightarrow Y$ such that $p\circ f=g\circ p$, we use the same terminology; replacing $X$ and $Y$ by suitable projective models on which $p$ becomes a morphism, the discussion below applies.) Fix a big and nef line bundle $L$ on $X$ and $H$ on $Y$. For an integer $1\leq i\leq \dim X-\dim Y$, define
\begin{align}
\deg_{i,L,H}(f|p)\colonequals (\pi_{1}^{*}p^{*}H^{\dim Y}\cdot\pi_{2}^{*}L^{i}\cdot\pi_{1}^{*}L^{\dim X-\dim Y-i})
\end{align}
where $\pi_{1}$ and $\pi_{2}$ denote the projections from the graph of $f$ (which is a closed subvariety of $X\times X$) onto the first and second factors, respectively. As for the dynamical degree, one can show that the limit
$$
\lambda_{i}(f|p)\colonequals \lim\limits_{n\to\infty}(\deg_{i,L,H}(f^{n}|p))^{1/n}
$$
exists and is independent of the choices of $L$ and $H$ (see \cite{MR4133708, MR4048444}); it is called the $i$-th \emph{relative dynamical degree} of $(f,p)$. Dang and Truong also proved the \textbf{log-concavity} of $\lambda_{i}(f|p)$ and the \textbf{relative dynamical degree formula}. Explicitly, for every $1\leq i\leq \dim X-\dim Y-1$, we have $\lambda_{i}(f|p)^{2}\geq\lambda_{i-1}(f|p)\lambda_{i+1}(f|p)$, and for all $0\leq i\leq \dim X$, we have
\begin{align}\label{relatif}
\lambda_{i}(f)=\max_{\substack{0\leq j\leq\dim Y\\ 0\leq i-j\leq \dim X-\dim Y}}\lambda_{j}(g)\lambda_{i-j}(f|p).
\end{align}
Similarly to the above, for every integer $1\leq i\leq \dim X-\dim Y$, we introduce the $i$-th \emph{relative cohomological Lyapunov multiplier} of $(f,p)$ as
\begin{align}\label{mu2}
\mu_{i}(f|p)\colonequals \frac{\lambda_{i}(f|p)}{\lambda_{i-1}(f|p)}.
\end{align}
Then we have $\mu_{1}(f|p)\geq\mu_{2}(f|p)\geq\dots\geq\mu_{\dim X-\dim Y}(f|p)>0$, by the log-concavity of $\lambda_{i}(f|p)$ above. Combining with the relative dynamical degree formula (\ref{relatif}), one can prove the following form of it, which only involves the cohomological Lyapunov multipliers.

\begin{theorem}[Relative dynamical degree formula]\label{rddf}
In the above situation, the two multisets
$$
\{\mu_{1}(f),\mu_{2}(f),\dots,\mu_{\dim X}(f)\}
$$
and
$$
\{\mu_{1}(g),\mu_{2}(g),\dots,\mu_{\dim Y}(g)\}\sqcup\{\mu_{1}(f|p),\mu_{2}(f|p),\dots,\mu_{\dim X-\dim Y}(f|p)\}
$$
are identical.
\end{theorem}

\begin{proof}
If $\lambda_{i}(f)=\lambda_{j}(g)\lambda_{i-j}(f|p)$ for some $j$, then by (\ref{relatif}) and log-concavity, $\lambda_{i+1}(f)$ equals $\lambda_{j+1}(g)\lambda_{i-j}(f|p)$ or $\lambda_{j}(g)\lambda_{i-j+1}(f|p)$, according as $\mu_{j+1}(g)\geq \mu_{i-j+1}(f|p)$ or $\mu_{j+1}(g)\leq \mu_{i-j+1}(f|p)$. Consequently, we have (for all $0\leq i\leq\dim X$)
$$
\lambda_{i}(f)=\lambda_{j_{i}}(g)\lambda_{k_{i}}(f|p),
$$
where $(j_{i},k_{i})\in\BN^{2}$ satisfy
$$(j_{0},k_{0})=(0,0),\quad (j_{\dim X},k_{\dim X})=(\dim Y,\dim X-\dim Y),
$$
and $(j_{i+1},k_{i+1})-(j_{i},k_{i})$ equals $(0,1)$ or $(1,0)$ for every $0\leq i\leq\dim X-1$. The above assertion follows immediately.
\end{proof}

\subsection{Endomorphisms of semi-abelian varieties}\label{subsec:endo}

\noindent Throughout this subsection, $G$ denotes a semi-abelian variety and $f\colon G\to G$ a dominant morphism. For a polynomial $P(x)=\sum_{i=0}^{m}a_{i}x^{i}$ with integer coefficients, denote by $P(f)$ the morphism $G\to G$ sending $g\in G$ to $\sum_{i=0}^{m}a_{i}\cdot f^{i}(g)\in G$. We say that $f$ \emph{is annihilated by} $P$ if $P(f)$ is the zero map. If $f$ is an endomorphism, then $P\mapsto P(f)$ is a ring homomorphism $\BZ[x]\to\End(G)$; in particular, $(PQ)(f)=P(f)\circ Q(f)$ for all $P,Q\in\BZ[x]$.

The goal of this subsection is to compute the cohomological Lyapunov multipliers of $f$ in terms of the characteristic polynomial of the linear part of $f$ acting on the Tate module of $G$; see Corollary \ref{multset}. We first show that translations do not change the dynamical degrees (Lemma \ref{weil}), then treat tori and abelian varieties separately (Lemma \ref{et}), and finally deduce the general case from the relative dynamical degree formula (Lemma \ref{zhenghe}).

\begin{lemma}\label{weil}
Let $f_{0}$ denote the endomorphism of $G$ defined by $g\mapsto f(g)-f(0)$. Then
\begin{enumerate}[label=\normalfont(\arabic*),leftmargin=*]
\item For every $0\leq i\leq\dim G$, we have $\lambda_{i}(f)=\lambda_{i}(f_{0})$, and hence $\mu_{i}(f)=\mu_{i}(f_{0})$ for all $1\leq i\leq\dim G$.

\item If $f_{0}$ is annihilated by a polynomial $P(x)\in\BZ[x]$, then $f$ is annihilated by the polynomial $P(x)(x-1)$.
\end{enumerate}
\end{lemma}

\begin{proof}
We first prove by induction that for every integer $k\geq0$ and every point $g\in G$, $f^{k}(g)=f_{0}^{k}(g)+f^{k}(0)$. The equality is trivial for $k=0$ and by definition for $k=1$. Suppose it holds for $k-1$ ($k\geq2$), then we have
\begin{align*}
f^{k}(g)&=f(f^{k-1}(g))=f_{0}(f^{k-1}(g))+f(0)=f_{0}(f_{0}^{k-1}(g)+f^{k-1}(0))+f(0)\\
&=f_{0}^{k}(g)+f_{0}(f^{k-1}(0))+f(0)=f_{0}^{k}(g)+f(f^{k-1}(0))=f_{0}^{k}(g)+f^{k}(0),
\end{align*}
where the third equality uses the induction hypothesis, the fourth uses that $f_{0}$ is an endomorphism, and the others are by definition.

From the above equality, we deduce that for any polynomial $P(x)\in\BZ[x]$, the map $P(f)-P(f_{0})\colon G\to G$ is constant. If moreover $P(f_{0})=0$, then $P(f)(g)$ is constant for all $g\in G$. In particular, we have $P(f)(g)=P(f)(f(g))$ for all $g\in G$, which is equivalent to $P(f)(f-{\rm id})(g)=0$ for all $g\in G$, i.e. $f$ is annihilated by the polynomial $P(x)(x-1)$. This proves (2).

It remains to prove (1). Consider the addition morphism $+\colon G\times G\to G$. By Weil's regularization theorem (see \cite{Bri22} and also the explanation below \cite[Theorem 2.4(ii)]{MR4920798}), there exists a projective $K$-variety $X$, a morphism $\rho\colon G\times X\to X$, and a birational map $\phi\colon G\dashrightarrow X$ such that the diagram below commutes.
\begin{displaymath}\label{X}
 \xymatrix{
 G\times G\ar[r]^{\quad +}\ar@{.>}[d]_{{\rm id}_{G}\times\phi} & G\ar@{.>}[d]^{\phi}\\
 G\times X\ar[r]^{\quad\rho} & X
 }
\end{displaymath}
For a point $g\in G$, write $\rho_{g}\colon X\to X$ for the morphism defined by $x\mapsto \rho(g,x)$. Recall that for every $n\geq1$, $f^{n}$ is the composition of $f_{0}^{n}$ with translation by $f^{n}(0)$. Viewing these maps as dominant rational self-maps of $X$ (via $\phi$), then $f^{n}$ is the composition of $f_{0}^{n}$ with the morphism $\rho_{f^{n}(0)}$.

Fix an ample line bundle $L$ on $X$. Since $G$ is connected, $\rho_{g}^{*}L$ is numerically equivalent to $L$ for every $g\in G$, which implies that $\deg_{i,L}(\rho_{g})$ is independent of $g$ for every $1\leq i\leq\dim X$. Denote this number by $d_{i}$. By \cite[Theorem 1(i)]{MR4133708}, there exists a constant $C>0$ such that for any pair $f_{1},f_{2}$ of dominant rational self-maps of $X$, we have
$$
\deg_{i,L}(f_{1}\circ f_{2})\leq C \deg_{i,L}(f_{1})\deg_{i,L}(f_{2}).
$$
Hence
\begin{align*}
\deg_{i,L}(f^{n})=\deg_{i,L}(\rho_{f^{n}(0)}\circ f_{0}^{n})\leq C\deg_{i,L}(\rho_{f^{n}(0)})\deg_{i,L}(f_{0}^{n})= Cd_{i}\cdot\deg_{i,L}(f_{0}^{n}).
\end{align*}
Taking the limit, we get
\begin{align*}
\lambda_{i}(f)&=\lim_{n\to\infty}\deg_{i,L}(f^{n})^{1/n}\leq \lim_{n\to\infty}(Cd_{i}\cdot\deg_{i,L}(f_{0}^{n}))^{1/n}=\lim_{n\to\infty}(\deg_{i,L}(f_{0}^{n}))^{1/n}=\lambda_{i}(f_{0}).
\end{align*}
Completely similarly, using $f_{0}^{n}=\rho_{-f^{n}(0)}\circ f^{n}$, we can deduce the inequality $\lambda_{i}(f_{0})\leq \lambda_{i}(f)$. Consequently, we must have $\lambda_{i}(f)=\lambda_{i}(f_{0})$.
\end{proof}

\medskip

\noindent\textbf{Tate modules and the polynomial $P_{f}$}\medskip

\noindent Fix a prime number $l\neq {\rm char}\, K$. For a semi-abelian variety $G$, let $T_{l}G=\varprojlim_{k}G[l^{k}]$ be its $l$-adic Tate module and put $V_{l}G=T_{l}G\otimes_{\BZ_{l}}\QQ_{l}$. A homomorphism $\phi\colon G\to G'$ of semi-abelian varieties induces a $\QQ_{l}$-linear map $V_{l}\phi\colon V_{l}G\to V_{l}G'$, and $\phi\mapsto V_{l}\phi$ is additive and compatible with compositions.

Let
$$
0\ \lra\ T\ \lra\ G\ \stackrel{p}{\lra}\ A\ \lra\ 0
$$
be the exact sequence of algebraic groups associated to $G$, where $T$ is the maximal subtorus of $G$ and $A$ is an abelian variety. Since every morphism from a torus to an abelian variety is constant, every endomorphism $\phi$ of $G$ maps $T$ into itself, and hence induces endomorphisms $\phi_{T}$ of $T$ and $\phi_{A}$ of $A$. Since $T(K)$ is divisible, the sequences $0\to T[l^{k}]\to G[l^{k}]\to A[l^{k}]\to0$ are exact, and we obtain an exact sequence
\begin{align}\label{tate}
0\ \lra\ V_{l}T\ \lra\ V_{l}G\ \lra\ V_{l}A\ \lra\ 0
\end{align}
compatible with $V_{l}\phi$, $V_{l}\phi_{T}$ and $V_{l}\phi_{A}$. In the same way, $V_{l}$ transforms every short exact sequence of semi-abelian varieties into a short exact sequence of $\QQ_{l}$-vector spaces, and every isogeny into an isomorphism.

Let $f_{0}$ be as in Lemma \ref{weil}, and write $f_{T}\colonequals(f_{0})_{T}$ and $f_{A}\colonequals(f_{0})_{A}$. Define
$$
P_{f}(x)\colonequals\det\left(x-V_{l}f_{0}\mid V_{l}G\right)\in\QQ_{l}[x].
$$
By (\ref{tate}), we have $P_{f}=P_{f_{T}}P_{f_{A}}$. If $G=\BG_{m}^{N}$ is a torus, then $f_{0}$ is of the form $(x_{1},\dots,x_{N})\mapsto (\prod_{i=1}^{N}x_{i}^{a_{i1}},\dots,\prod_{i=1}^{N}x_{i}^{a_{iN}})$, where the $a_{ij}\,(1\leq i,j\leq N)$ are integers; it acts on $G[l^{k}]=\mu_{l^{k}}^{N}$ through the transpose of the matrix $M=(a_{ij})_{1\leq i,j\leq N}$, so that $P_{f}$ is the characteristic polynomial of $M$. If $G$ is an abelian variety, then by the canonical isomorphism $H_{\text{\rm \'et}}^{1}(G,\QQ_{l})\cong {\rm Hom}_{\BZ_{l}}(T_{l}G,\BZ_{l})\otimes_{\BZ_{l}}\BQ_{l}$ and the fact that translations act trivially on $H_{\text{\rm \'et}}^{1}(G,\QQ_{l})$, $P_{f}$ is the characteristic polynomial of the $\QQ_{l}$-linear map $f^{*}\colon H_{\text{\rm \'et}}^{1}(G,\QQ_{l})\to H_{\text{\rm \'et}}^{1}(G,\QQ_{l})$.

We first show that the dynamical degrees of monomial maps do not depend on the characteristic. This will allow us to use the results of \cite{FW,Lin}, which are proved over $\CC$.

\begin{lemma}\label{monomial}
Let $N\geq1$ and let $M=(a_{ij})_{1\leq i,j\leq N}$ be an integer matrix with $\det M\neq0$. For an algebraically closed field $k$, let $f_{M,k}\colon\BG_{m,k}^{N}\to\BG_{m,k}^{N}$ be the monomial map $(x_{1},\dots,x_{N})\mapsto (\prod_{i=1}^{N}x_{i}^{a_{i1}},\dots,\prod_{i=1}^{N}x_{i}^{a_{iN}})$, viewed as a dominant rational self-map of $X_{k}=(\BP_{k}^{1})^{N}$, and let $L_{k}=\CO(1,\dots,1)$ on $X_{k}$. Then for every $0\leq i\leq N$, the integer $\deg_{i,L_{k}}(f_{M,k})$ only depends on $M$ and $i$, but not on $k$. Consequently, $\lambda_{i}(f_{M,k})$ does not depend on $k$; in particular, it does not depend on the characteristic of $k$.
\end{lemma}

\begin{proof}
The idea is that the graphs of the $f_{M,k}$ are the fibres of a single scheme which is flat over ${\rm Spec}\,\BZ$, so that the degrees, being intersection numbers on these fibres, are the same for all $k$.

Let $T=\BG_{m,\BZ}^{N}$ and let $T'\subseteq T\times T$ be the graph of $f_{M}$, i.e. the image of the homomorphism $t\mapsto(t,f_{M}(t))$, which induces an isomorphism $T\cong T'$. Let $x_{1},\dots,x_{N}$ be the coordinates of $T$, and for $u=(u_{1},\dots,u_{N})\in\BZ^{N}$ write $x^{u}\colonequals x_{1}^{u_{1}}\cdots x_{N}^{u_{N}}$ for the corresponding Laurent monomial (i.e. character of $T$). Thus for every ring $R$, the coordinate ring of $T_{R}$ is $R[x_{1}^{\pm1},\dots,x_{N}^{\pm1}]$, which is a free $R$-module with basis $\{x^{u}\}_{u\in\BZ^{N}}$. Write $y_{1},\dots,y_{2N}$ for the coordinates of $T\times T=\BG_{m,\BZ}^{2N}$. Under the isomorphism $T\cong T'$, the restriction of $y_{j}$ to $T'$ is the monomial $x^{u_{j}}$, where $u_{j}=e_{j}$ and $u_{N+j}=(a_{1j},\dots,a_{Nj})$ for $1\leq j\leq N$; here $e_{1},\dots,e_{N}$ is the standard basis of $\BZ^{N}$. In other words, $y_{j}|_{T'}=x_{j}$ and $y_{N+j}|_{T'}=\prod_{i=1}^{N}x_{i}^{a_{ij}}$.

The scheme $(\BP_{\BZ}^{1})^{2N}$ is covered by the $2^{2N}$ affine open subsets $U_{\epsilon}={\rm Spec}\,\BZ[y_{1}^{\epsilon_{1}},\dots,y_{2N}^{\epsilon_{2N}}]$, $\epsilon\in\{\pm1\}^{2N}$, each of which contains $T\times T$. For every ring $R$, let
$$
\varphi_{\epsilon,R}\colon R[y_{1}^{\epsilon_{1}},\dots,y_{2N}^{\epsilon_{2N}}]\lra R[x_{1}^{\pm1},\dots,x_{N}^{\pm1}],\quad y_{j}^{\epsilon_{j}}\longmapsto x^{\epsilon_{j}u_{j}}
$$
be the ring homomorphism corresponding to the morphism $T'_{R}\to U_{\epsilon,R}$. Then the scheme-theoretic closure of $T'_{R}$ in $U_{\epsilon,R}$ is the closed subscheme defined by the ideal $I_{\epsilon,R}\colonequals\ker\varphi_{\epsilon,R}$. The $R$-module $R[y_{1}^{\epsilon_{1}},\dots,y_{2N}^{\epsilon_{2N}}]$ has the basis consisting of the monomials $y^{a}\colonequals\prod_{j=1}^{2N}y_{j}^{\epsilon_{j}a_{j}}$, $a\in\BN^{2N}$, and $\varphi_{\epsilon,R}$ maps $y^{a}$ to the monomial $x^{\pi(a)}$, where $\pi(a)\colonequals\sum_{j=1}^{2N}a_{j}\epsilon_{j}u_{j}$. Since distinct monomials $x^{u}$ are linearly independent over $R$, it follows that $I_{\epsilon,R}$ is the $R$-submodule spanned by the binomials $y^{a}-y^{b}$ with $\pi(a)=\pi(b)$. As these binomials have coefficients $\pm1$ and do not depend on $R$, the ideal $I_{\epsilon,R}$ is generated by the image of $I_{\epsilon,\BZ}$, and hence
$$
R[y_{1}^{\epsilon_{1}},\dots,y_{2N}^{\epsilon_{2N}}]/I_{\epsilon,R}\cong\left(\BZ[y_{1}^{\epsilon_{1}},\dots,y_{2N}^{\epsilon_{2N}}]/I_{\epsilon,\BZ}\right)\otimes_{\BZ}R.
$$
Moreover, $\BZ[y_{1}^{\epsilon_{1}},\dots,y_{2N}^{\epsilon_{2N}}]/I_{\epsilon,\BZ}\cong\Im(\varphi_{\epsilon,\BZ})\subseteq\BZ[x_{1}^{\pm1},\dots,x_{N}^{\pm1}]$ is torsion-free, i.e. flat over $\BZ$. Gluing, we see that the scheme-theoretic closure $\Gamma_{\BZ}$ of $T'$ in $(\BP_{\BZ}^{1})^{2N}$ is flat and projective over ${\rm Spec}\,\BZ$, and that for every algebraically closed field $k$, the base change $\Gamma_{\BZ}\otimes_{\BZ}k$ is the closure of $T'_{k}$ in $X_{k}\times X_{k}$, i.e. the graph $\Gamma_{k}$ of $f_{M,k}$.

Let $\pi_{1},\pi_{2}\colon\Gamma_{\BZ}\to(\BP_{\BZ}^{1})^{N}$ be the two projections and put $\CL_{1}=\pi_{2}^{*}\CO(1,\dots,1)$ and $\CL_{2}=\pi_{1}^{*}\CO(1,\dots,1)$. Recall (see \cite[Chapter I, \S1]{Kle66}) that for a projective scheme $Y$ of dimension at most $N$ over a field and line bundles $\CM_{1},\CM_{2}$ on $Y$, the Euler characteristic $\chi(Y,\CM_{1}^{\otimes a}\otimes\CM_{2}^{\otimes b})$ is a polynomial in $(a,b)$ of total degree at most $N$, whose coefficient of $a^{i}b^{N-i}$ equals $(\CM_{1}^{i}\cdot\CM_{2}^{N-i})/(i!(N-i)!)$. Since $\Gamma_{\BZ}$ is flat and projective over the connected scheme ${\rm Spec}\,\BZ$, for all integers $a,b$, the Euler characteristic of $\CL_{1}^{\otimes a}\otimes\CL_{2}^{\otimes b}$ on the fibres of $\Gamma_{\BZ}\to{\rm Spec}\,\BZ$ is constant (see \cite[\S5]{MR282985}); it is also invariant under extensions of the base field. Therefore $\deg_{i,L_{k}}(f_{M,k})=((\CL_{1}|_{\Gamma_{k}})^{i}\cdot(\CL_{2}|_{\Gamma_{k}})^{N-i})$ does not depend on $k$. Finally, since $f_{M,k}^{n}=f_{M^{n},k}$, applying this to $M^{n}$ for all $n\geq1$ gives the last assertion.
\end{proof}

\begin{lemma}\label{et}
Suppose that $G$ is an abelian variety or a torus. Then $P_{f}$ has integer coefficients and does not depend on $l$. Let $d=\deg P_{f}=\dim V_{l}G$ and let $\rho_{1},\rho_{2},\dots,\rho_{d}$ be all the roots of $P_{f}$ (counted with multiplicities) such that $|\rho_{1}|\geq|\rho_{2}|\geq\dots\geq|\rho_{d}|$. Then
\begin{enumerate}[label=\normalfont(\arabic*),leftmargin=*]
\item If $G$ is an abelian variety, we have $|\rho_{2i-1}|=|\rho_{2i}|$ and $\mu_{i}(f)=|\rho_{2i-1}\rho_{2i}|$ for every $1\leq i\leq\dim G$.

\item If $G$ is a torus, we have $\mu_{i}(f)=|\rho_{i}|$ for every $1\leq i\leq\dim G$.
\end{enumerate}
\end{lemma}

\begin{proof}
When $G$ is an abelian variety, by \cite[\S19, Theorem 4]{MR282985}, the characteristic polynomial of $V_{l}f_{0}$ has integer coefficients and does not depend on $l$. Recall that $P_{f}$ is the characteristic polynomial of $f^{*}$ on $H_{\text{\rm \'et}}^{1}(G,\QQ_{l})$. By \cite[Theorems 1.1 and 1.9 and (5.3)]{MR4705374} (see also \cite[Theorem 1.2]{Xies}), we deduce that $|\rho_{2i-1}|=|\rho_{2i}|$ and $\lambda_{i}(f)=\prod_{j=1}^{2i}|\rho_{j}|$. Then from definition (\ref{mu}) it follows that (1) holds.

Now suppose $G=\BG_{m}^{N}$ is a torus. By Lemma \ref{weil}(1), we may assume that $f=f_{0}$ is an endomorphism, i.e. $f=f_{M}$ is the monomial map associated to an integer matrix $M$ with $\det M\neq0$. Then $P_{f}$ is the characteristic polynomial of $M$; in particular, it has integer coefficients and does not depend on $l$. When $K=\CC$, by \cite[Corollary B]{FW} or \cite[Theorem 1]{Lin}, we have $\lambda_{i}(f_{M})=\prod_{j=1}^{i}|\rho_{j}|$, and (2) follows from definition (\ref{mu}). By Lemma \ref{monomial}, $\lambda_{i}(f_{M})$ does not depend on the base field, hence (2) holds in general.
\end{proof}

\begin{lemma}\label{gfp}\leavevmode
\begin{enumerate}[label=\normalfont(\arabic*),leftmargin=*]
\item The polynomial $P_{f}=P_{f_{T}}P_{f_{A}}$ has integer coefficients and does not depend on $l$.

\item The endomorphism $f_{0}$ is annihilated by $P_{f}$.

\item If $f_{0}$ is annihilated by a polynomial $Q\in\BZ[x]$, then every root of $P_{f}$ is a root of $Q$.
\end{enumerate}
\end{lemma}

\begin{proof}
Since $f_{0}$ is surjective with finite kernel, so are $f_{T}$ and $f_{A}$. Hence (1) follows from (\ref{tate}) and Lemma \ref{et}.

We claim that the ring homomorphism $\End(G)\to\End_{\QQ_{l}}(V_{l}G)$, $\phi\mapsto V_{l}\phi$, is injective. Indeed, if $V_{l}\phi=0$, then $\phi$ vanishes on all $l$-power torsion points of $G$, since $T_{l}G$ is torsion-free. These points are Zariski dense in $G$: otherwise their Zariski closure $Z$ is a proper closed subgroup of $G$, so $G/Z^{0}$ is a nonzero semi-abelian variety and the image of $G[l^{k}]$ in $G/Z^{0}$ is contained in the finite group $Z/Z^{0}$ for all $k$; but $G[l^{k}]\to(G/Z^{0})[l^{k}]$ is surjective as $Z^{0}(K)$ is divisible, and $|(G/Z^{0})[l^{k}]|\to\infty$ as $k\to\infty$, a contradiction. Since $\ker\phi$ is closed, we get $\phi=0$.

For every $Q\in\BZ[x]$, we have $V_{l}(Q(f_{0}))=Q(V_{l}f_{0})$. By the Cayley--Hamilton theorem, $V_{l}(P_{f}(f_{0}))=P_{f}(V_{l}f_{0})=0$, so $P_{f}(f_{0})=0$ by the claim. This proves (2). If $Q(f_{0})=0$, then $Q(V_{l}f_{0})=0$, so the minimal polynomial of $V_{l}f_{0}$ divides $Q$; since the minimal polynomial and the characteristic polynomial of $V_{l}f_{0}$ have the same roots, (3) follows.
\end{proof}

\begin{lemma}\label{zhenghe}
Let $0\to H\to G\to Q\to 0$ be an exact sequence of $K$-semi-abelian varieties. Let $f_{H}, f_{G}, f_{Q}$ be dominant endomorphisms of $H,G,Q$ respectively such that the diagram
\begin{displaymath}
 \xymatrix{
 0\ar[r] & H\ar[r]\ar[d]_{f_{H}}& G\ar[r]\ar[d]_{f_{G}} & Q \ar[r]\ar[d]_{f_{Q}} & 0\\
 0\ar[r] & H\ar[r]& G\ar[r]& Q\ar[r] & 0\\
 }
\end{displaymath}
commutes. Then the two multisets
$$\{\mu_{1}(f_{G}),\mu_{2}(f_{G}),\dots,\mu_{\dim G}(f_{G})\}$$
and
$$
\{\mu_{1}(f_{H}),\mu_{2}(f_{H}),\dots,\mu_{\dim H}(f_{H})\}\sqcup\{\mu_{1}(f_{Q}),\mu_{2}(f_{Q}),\dots,\mu_{\dim Q}(f_{Q})\}
$$
are identical.
\end{lemma}

\begin{proof}
\textbf{Step 1: the case $H=T$ and $Q=A$.} The idea is to compactify $G$ fibrewise over $A$ and to show that the relative dynamical degrees of $f$ over $A$ are the dynamical degrees of $f_{T}$ on the fibre over $0$. In this step, we assume that $H=T$ is the maximal subtorus of $G$ and $Q=A=G/T$, and we write $f=f_{G}$, so that $f_{H}=f_{T}$ and $f_{Q}=f_{A}$. Let $N=\dim T$ and fix an isomorphism $T\cong\BG_{m}^{N}$. Let $X=(\BP^{1})^{N}$, equipped with the natural action of $\BG_{m}^{N}$ extending the action of $\BG_{m}^{N}$ on itself. The torus $T$ acts on the product $G\times X$ by
$$
t\cdot (g,x)=(t\cdot g,t^{-1}\cdot x),\quad\quad \forall\, t\in T,\, g\in G,\, x\in X,
$$
where the left action is the given one on $G$ and the right action is the natural torus action on $X$. Define
$$
\ol{G}\colonequals (G\times X)/T,
$$
which is a compactification of $G$\footnote{$\ol{G}$ is called the \emph{direct image of $G$ under the morphism $\BG_{m}^{N}\hookrightarrow X$}, see \cite[\S 3.1]{MR1832991} and \cite[\S 2.2]{MR4404794} for more details.}. Concretely, writing the $T$-torsor $p\colon G\to A$ as the fibre product over $A$ of the $\BG_{m}$-torsors associated to line bundles $\CM_{1},\dots,\CM_{N}$ on $A$, we have $\ol{G}\cong\BP(\CO_{A}\oplus\CM_{1})\times_{A}\dots\times_{A}\BP(\CO_{A}\oplus\CM_{N})$; in particular, $\ol{G}$ is smooth and projective. The homomorphism $p\colon G\to A$ extends to a proper morphism $\ol{p}\colon \ol{G}\to A$ whose fibres are all isomorphic to $X$, and the fibre $\ol{G}_{0}\colonequals\ol{p}^{-1}(0)\cong X$ is the closure of $T$ in $\ol{G}$. The addition on $G$ extends to an action $\rho\colon G\times\ol{G}\to\ol{G}$ such that $\ol{p}(\rho(g,x))=p(g)+\ol{p}(x)$. For a point $g\in G$, denote by $\rho_{g}\colon\ol{G}\to\ol{G}$ the morphism defined by $x\mapsto \rho(g,x)$.

Viewing $f$ as a dominant rational self-map of $\ol{G}$ (via the compactification $G\hookrightarrow\ol{G}$), we have $\ol{p}\circ f=f_{A}\circ\ol{p}$. By the relative dynamical degree formula (Theorem \ref{rddf}), the multiset $\{\mu_{1}(f),\mu_{2}(f),\dots,\mu_{\dim G}(f)\}$ equals
$$
\{\mu_{1}(f_{A}),\mu_{2}(f_{A}),\dots,\mu_{\dim A}(f_{A})\}\sqcup\{\mu_{1}(f|\ol{p}),\mu_{2}(f|\ol{p}),\dots,\mu_{N}(f|\ol{p})\}.
$$
It is enough to show that $\mu_{i}(f|\ol{p})=\mu_{i}(f_{T})$ for all $1\leq i\leq N$.

Fix ample line bundles $L$ on $\ol{G}$ and $L_{A}$ on $A$, respectively. Set $L_{0}\colonequals L|_{\ol{G}_{0}}$, which is an ample line bundle on $\ol{G}_{0}$. Let $\Gamma_{f}\subseteq\ol{G}\times\ol{G}$ be the graph of $f$ (i.e. the closure of the graph of $f|_{G}$), let $\pi_{1},\pi_{2}$ be its projections onto the two factors, and put $q\colonequals\ol{p}\circ\pi_{1}\colon\Gamma_{f}\to A$. Similarly, let $\Gamma_{f_{T}}\subseteq\ol{G}_{0}\times\ol{G}_{0}$ be the graph of $f_{T}\colon\ol{G}_{0}\dashrightarrow\ol{G}_{0}$, and let $\pi_{1,0},\pi_{2,0}$ be its projections.

Let $G$ act on $\ol{G}\times\ol{G}$ by $g\cdot(x,y)=(\rho_{g}(x),\rho_{f(g)}(y))$. Since $f$ is an endomorphism, we have $f(g+x)=f(g)+f(x)$, so the graph of $f|_{G}$, and hence $\Gamma_{f}$, is stable under this action; moreover, $q(g\cdot z)=p(g)+q(z)$ for all $g\in G$ and $z\in\Gamma_{f}$. We claim:
\begin{enumerate}[label=\normalfont(\alph*),leftmargin=*]
\item the morphism $q$ is flat;
\item $\Gamma_{f_{T}}$ is the unique irreducible component of the fibre $q^{-1}(0)$, and it has multiplicity $1$, i.e. $[q^{-1}(0)]=[\Gamma_{f_{T}}]$ as cycles.
\end{enumerate}
By generic flatness, $q$ is flat over a nonempty open subset $U\subseteq A$. Since $G(K)\to A(K)$ is surjective and $q$ is $G$-equivariant, the translates of $U$ cover $A$, so $q$ is flat. This proves (a). For (b), note that $\Gamma_{f}\cap(G\times\ol{G})$ is the graph of $f|_{G}$, which is isomorphic to $G$ via $\pi_{1}$, and under this isomorphism $q$ corresponds to $p\colon G\to A$. Hence $q^{-1}(0)\cap(G\times\ol{G})$ is the graph of $f_{T}|_{T}$, which is reduced and irreducible of dimension $N$. On the other hand, $Z\colonequals\Gamma_{f}\cap((\ol{G}\backslash G)\times\ol{G})$ is a $G$-stable proper closed subset of $\Gamma_{f}$, so $\dim Z\leq\dim G-1$. Since the fibres of $q|_{Z}\colon Z\to A$ are all isomorphic to each other (via the $G$-action), each of them has dimension at most $\dim G-1-\dim A=N-1$. As $q$ is flat, every irreducible component of $q^{-1}(0)$ has dimension $\dim\Gamma_{f}-\dim A=N$ (see \cite[III, Corollary 9.6]{Har77}). Therefore every irreducible component of $q^{-1}(0)$ meets $G\times\ol{G}$, and (b) follows.

Geometrically, (a) and (b) say that every fibre of $q$ looks like $\Gamma_{f_{T}}$. More precisely, for $a\in A$, let $\ol{G}_{a}=\ol{p}^{-1}(a)$, let $f_{a}=f|_{\ol{G}_{a}}\colon\ol{G}_{a}\dashrightarrow\ol{G}_{f_{A}(a)}$ and let $\Gamma_{f_{a}}$ be its graph. Take $g\in p^{-1}(a)$. Since $f(g+t)=f(g)+f(t)$ for $t\in T$, the diagram
\begin{displaymath}
 \xymatrix@C=5em@R=3em{
 \ol{G}_{0}\ar@{.>}[r]^{f_{T}}\ar[d]_{\rho_{g}}^{\simeq} & \ol{G}_{0}\ar[d]^{\rho_{f(g)}}_{\simeq}\\
 \ol{G}_{a}\ar@{.>}[r]^{f_{a}} & \ol{G}_{f_{A}(a)}
 }
\end{displaymath}
commutes, and the isomorphism $z\mapsto g\cdot z$ of $\Gamma_{f}$ maps $q^{-1}(0)$ onto $q^{-1}(a)$ and $\Gamma_{f_{T}}$ onto $\Gamma_{f_{a}}$. Hence by (b), we have $[q^{-1}(a)]=[\Gamma_{f_{a}}]$ for every $a\in A$, and $\Gamma_{f_{a}}\cong\Gamma_{f_{T}}$ compatibly with the projections. In the computation below, we simply work with the fibre over $0$.

Since any two $0$-cycles of the same degree on $A$ are algebraically equivalent, and flat pull-back is compatible with Chern classes and preserves algebraic equivalence (see \cite[\S10.3]{Ful98}), (a) and (b) imply that $q^{*}(c_{1}(L_{A})^{\dim A}\cap[A])$ is algebraically equivalent to $(L_{A}^{\dim A})\cdot[\Gamma_{f_{T}}]$. We then have
\begin{align*}
\deg_{i,L,L_{A}}(f|\ol{p})&=(\pi_{1}^{*}\ol{p}^{*}L_{A}^{\dim A}\cdot\pi_{2}^{*}L^{i}\cdot\pi_{1}^{*}L^{\dim G-\dim A-i})\\
&=(L_{A}^{\dim A})\cdot((\pi_{2}^{*}L|_{\Gamma_{f_{T}}})^{i}\cdot(\pi_{1}^{*}L|_{\Gamma_{f_{T}}})^{N-i})\\
&=(L_{A}^{\dim A})\cdot((\pi_{2,0}^{*}L_{0})^{i}\cdot(\pi_{1,0}^{*}L_{0})^{N-i})\\
&=(L_{A}^{\dim A})\cdot\deg_{i,L_{0}}(f_{T}).
\end{align*}
For every $n\geq1$ and $0\leq i\leq N$, replacing $f$ by $f^{n}$ (which is again an endomorphism, with $(f^{n})_{T}=f_{T}^{n}$), the same argument shows that
\begin{align*}
\deg_{i,L,L_{A}}(f^{n}|\ol{p})=(L_{A}^{\dim A})\cdot\deg_{i,L_{0}}(f_{T}^{n}),
\end{align*}
which implies $\lambda_{i}(f|\ol{p})=\lambda_{i}(f_{T})$ by taking the $n$-th root of both sides and letting $n$ tend to infinity. Hence (by definition (\ref{mu2})) $\mu_{i}(f|\ol{p})=\mu_{i}(f_{T})$ for all $1\leq i\leq N$.

Combining Step 1 with Lemmas \ref{weil}(1) and \ref{et}, we obtain the following. Let $G'$ be a semi-abelian variety with maximal subtorus $T'$ and $A'=G'/T'$, and let $\phi$ be a dominant endomorphism of $G'$. Let $\sigma_{1},\dots,\sigma_{\dim T'}$ be the roots of $P_{\phi_{T'}}$, and let $\rho_{1},\dots,\rho_{2\dim A'}$ be the roots of $P_{\phi_{A'}}$, ordered so that $|\rho_{1}|\geq\dots\geq|\rho_{2\dim A'}|$. Then the multiset $\{\mu_{1}(\phi),\dots,\mu_{\dim G'}(\phi)\}$ equals
\begin{align}\label{multformula}
\{|\sigma_{1}|,\dots,|\sigma_{\dim T'}|\}\sqcup\{|\rho_{1}\rho_{2}|,|\rho_{3}\rho_{4}|,\dots,|\rho_{2\dim A'-1}\rho_{2\dim A'}|\}.
\end{align}
By Lemma \ref{et}(1), every value of $|\rho_{j}|$ occurs an even number of times among $|\rho_{1}|,\dots,|\rho_{2\dim A'}|$, and the second multiset in (\ref{multformula}) is obtained by replacing each pair of roots with the same absolute value $r$ by the number $r^{2}$. In particular, (\ref{multformula}) only depends on the multisets of roots of $P_{\phi_{T'}}$ and $P_{\phi_{A'}}$, and it is additive: if $P_{\phi_{T'}}=P'_{1}P'_{2}$ and $P_{\phi_{A'}}=P''_{1}P''_{2}$, where the absolute values of the roots of each of $P''_{1}$ and $P''_{2}$ have the above evenness property, then (\ref{multformula}) is the disjoint union of the two multisets constructed in the same way from $(P'_{1},P''_{1})$ and from $(P'_{2},P''_{2})$.

\textbf{Step 2: the general case.} For $E\in\{H,G,Q\}$, let $T_{E}$ be the maximal subtorus of $E$ and let $A_{E}=E/T_{E}$. The image of $T_{G}$ in $Q$ is a subtorus $T'$ such that $Q/T'$ is a quotient of $A_{G}$, hence an abelian variety; thus $T'=T_{Q}$. Hence we obtain the following commutative diagram with exact rows and columns, which is compatible with the endomorphisms induced by $f_{H},f_{G},f_{Q}$:
\begin{displaymath}
 \xymatrix@!C@R=1.5em@C=0.6em{
  & 0\ar[d] & 0\ar[d] & 0\ar[d] & \\
 0\ar[r] & H\cap T_{G}\ar[r]\ar[d] & T_{G}\ar[r]\ar[d] & T_{Q}\ar[r]\ar[d] & 0\\
 0\ar[r] & H\ar[r]\ar[d] & G\ar[r]\ar[d] & Q\ar[r]\ar[d] & 0\\
 0\ar[r] & H/(H\cap T_{G})\ar[r]\ar[d] & A_{G}\ar[r]\ar[d] & A_{Q}\ar[r]\ar[d] & 0\\
  & 0 & 0 & 0 &
 }
\end{displaymath}
Moreover, $(H\cap T_{G})_{\red}^{0}$ is a subtorus of $H$ containing $T_{H}$, hence equal to $T_{H}$. Therefore, the first and the last rows give exact sequences
$$
0\lra T_{H}\lra T_{G}\lra T_{G}/T_{H}\lra0,\qquad 0\lra H/(H\cap T_{G})\lra A_{G}\lra A_{Q}\lra 0,
$$
where the natural maps $T_{G}/T_{H}\to T_{Q}$ and $A_{H}\to H/(H\cap T_{G})$ are isogenies, and all these maps are compatible with the endomorphisms induced by $f_{H},f_{G},f_{Q}$. Applying $V_{l}$, we get
$$
P_{(f_{G})_{T_{G}}}=P_{(f_{H})_{T_{H}}}P_{(f_{Q})_{T_{Q}}}\quad\text{and}\quad P_{(f_{G})_{A_{G}}}=P_{(f_{H})_{A_{H}}}P_{(f_{Q})_{A_{Q}}}.
$$
The lemma now follows from (\ref{multformula}) applied to $f_{H}$, $f_{G}$ and $f_{Q}$, together with its additivity.
\end{proof}

We summarize the computation of the cohomological Lyapunov multipliers in the following corollary. Recall that $f$ is a dominant morphism of $G$, and $f_{T},f_{A}$ are the endomorphisms of $T,A$ induced by $f_{0}$. From now on, $p$ always denotes a prime number (in our applications, $p={\rm char}\,K$), and we say that a positive real number is a \emph{rational power of $p$} if it belongs to $p^{\BQ}\colonequals\{p^{r}\mid r\in\BQ\}$.

\begin{corollary}\label{multset}
Let $\sigma_{1},\dots,\sigma_{\dim T}$ be the roots of $P_{f_{T}}$ and let $\rho_{1},\dots,\rho_{2\dim A}$ be the roots of $P_{f_{A}}$, ordered so that $|\rho_{1}|\geq\dots\geq|\rho_{2\dim A}|$. Then $|\rho_{2i-1}|=|\rho_{2i}|$ for $1\leq i\leq\dim A$, and the multiset $\{\mu_{1}(f),\dots,\mu_{\dim G}(f)\}$ equals
$$
\{|\sigma_{1}|,\dots,|\sigma_{\dim T}|\}\sqcup\{|\rho_{1}\rho_{2}|,|\rho_{3}\rho_{4}|,\dots,|\rho_{2\dim A-1}\rho_{2\dim A}|\}.
$$
In particular, the following hold.
\begin{enumerate}[label=\normalfont(\arabic*),leftmargin=*]
\item Every $\mu_{i}(f)$ is an algebraic integer.

\item The number of $1\leq i\leq\dim G$ such that $\mu_{i}(f)$ is a rational power of $p$ equals the number of roots of $P_{f_{T}}$ whose absolute values are rational powers of $p$, plus half of the number of such roots of $P_{f_{A}}$ (all roots counted with multiplicities). Consequently, if none (resp. at most one) of the $\mu_{i}(f)$ is a rational power of $p$, then $P_{f}$ has no root (resp. at most two roots, counted with multiplicities) whose absolute value is a rational power of $p$.

\item All $\mu_{i}(f)$ are rational powers of $p$ if and only if the absolute values of all roots of $P_{f}$ are rational powers of $p$.
\end{enumerate}
\end{corollary}

\begin{proof}
The first assertion is (\ref{multformula}) applied to $\phi=f_{0}$, together with Lemma \ref{weil}(1). Since $P_{f_{T}}$ and $P_{f_{A}}$ are monic with integer coefficients (Lemma \ref{gfp}(1)), the numbers $\sigma_{j},\ol{\sigma_{j}},\rho_{j},\ol{\rho_{j}}$ are algebraic integers. Hence $|\rho_{2i-1}\rho_{2i}|=|\rho_{2i}|^{2}=\rho_{2i}\ol{\rho_{2i}}$ is an algebraic integer, and so is $|\sigma_{j}|$, as a root of $x^{2}-\sigma_{j}\ol{\sigma_{j}}$. This proves (1). Since $|\rho_{2i-1}\rho_{2i}|=|\rho_{2i-1}|^{2}=|\rho_{2i}|^{2}$ is a rational power of $p$ if and only if both $|\rho_{2i-1}|$ and $|\rho_{2i}|$ are, (2) and (3) follow from the first assertion and $P_{f}=P_{f_{T}}P_{f_{A}}$.
\end{proof}

\subsection{Zeros of linear recurrence sequences}\label{subsec:lrs}

\noindent In this subsection, we collect the results on linear recurrence sequences and polynomial-exponential equations that will be used in \S\ref{section4} and \S\ref{section5}. Besides some elementary facts, the main tools are the Skolem--Mahler--Lech theorem and Laurent's theorem (Theorems \ref{sml0} and \ref{laurentthm}), together with their consequences, Propositions \ref{ml} and \ref{laurent1}.

Let $M$ be an abelian group, written additively, and let $M^{\BN}$ be the group of sequences $u=\{u_{n}\}_{n\geq0}$ in $M$. The polynomial ring $\BZ[x]$ acts on $M^{\BN}$ via $(x\cdot u)_{n}=u_{n+1}$; explicitly, for $P(x)=\sum_{k}c_{k}x^{k}\in\BZ[x]$, we have $(P\cdot u)_{n}=\sum_{k}c_{k}u_{n+k}$. This makes $M^{\BN}$ a $\BZ[x]$-module.

\begin{definition}\label{lrs}
A sequence $u\in M^{\BN}$ is \emph{annihilated by} $P\in\BZ[x]$ if $P\cdot u=0$. We say that $u$ is a \emph{linear recurrence sequence} (in $M$) if it is annihilated by some monic polynomial $P$ with integer coefficients.
\end{definition}

For instance, if $P(x)=x^{m}-a_{m-1}x^{m-1}-\dots-a_{0}$, then $u$ is annihilated by $P$ if and only if $u_{n+m}=a_{m-1}u_{n+m-1}+\dots+a_{0}u_{n}$ for all $n\geq0$. We shall freely use the following elementary facts.

\begin{lemma}\label{lrsbasic}
Let $u\in M^{\BN}$ be annihilated by a monic polynomial $P\in\BZ[x]$ of degree $m$.
\begin{enumerate}[label=\normalfont(\arabic*),leftmargin=*]
\item For every homomorphism $\phi\colon M\to M'$ of abelian groups, the sequence $\{\phi(u_{n})\}_{n\geq0}$ is annihilated by $P$.

\item Every $u_{n}$ lies in the subgroup generated by $u_{0},\dots,u_{m-1}$. In particular, $\{u_{n}\}_{n\geq0}$ is contained in a finitely generated subgroup of $M$.

\item For $a\in M$ and $R\in\BZ[x]$, we have $(R\cdot\{na\}_{n\geq0})_{n}=(nR(1)+R'(1))\cdot a$. In particular, $\{na\}_{n\geq0}$ is annihilated by $(x-1)^{2}$, and $\{u_{n}-a\}_{n\geq0}$ is annihilated by $P(x)(x-1)$, and even by $P$ if $P(1)=0$.

\item Write $P(x)=\prod_{\alpha}(x-\alpha)^{m_{\alpha}}$ in $\CC[x]$. For an integer $d\geq1$, put
$$
P^{[d]}(x)\colonequals\prod_{\beta}(x-\beta)^{\max\{m_{\alpha}\mid \alpha^{d}=\beta\}},
$$
where $\beta$ runs through the $d$-th powers of the roots of $P$. Then $P^{[d]}$ is a monic polynomial with integer coefficients, and for every integer $b\geq0$, the sequence $\{u_{dn+b}\}_{n\geq0}$ is annihilated by $P^{[d]}$.

\item If $M$ is finite, then $u$ is eventually periodic, i.e. there exist integers $N_{1}\geq0$ and $e\geq1$ such that $u_{n+e}=u_{n}$ for all $n\geq N_{1}$.

\item If $M\subseteq\CC$ (e.g. $M=\BZ$), then, with notation as in (4), there exist polynomials $R_{\alpha}\in\CC[x]$ with $\deg R_{\alpha}<m_{\alpha}$ such that $u_{n}=\sum_{\alpha\neq0}R_{\alpha}(n)\alpha^{n}$ for all $n\geq m_{0}$, where $m_{0}$ denotes the multiplicity of $0$ as a root of $P$. In particular, $R_{\alpha}$ is constant if $\alpha$ is a simple root of $P$.
\end{enumerate}
\end{lemma}

\begin{proof}
Assertions (1), (2), (3) and (5) are straightforward, and (6) is classical. For (4), the multiset of roots of $P^{[d]}$ is stable under ${\rm Gal}(\ol{\BQ}/\BQ)$ since that of $P$ is, and these roots are algebraic integers; hence $P^{[d]}\in\BZ[x]$. Every root $\alpha$ of $P$ is a root of $P^{[d]}(x^{d})$ of multiplicity at least $m_{\alpha}$ (note that $x^{d}-\alpha^{d}$ has simple roots if $\alpha\neq0$). Hence $P$ divides $P^{[d]}(x^{d})$ in $\BQ[x]$, and also in $\BZ[x]$ since $P$ is monic. It follows that $P^{[d]}(x^{d})\cdot u=0$, and taking the $(dn+b)$-th term, we get $(P^{[d]}\cdot\{u_{dk+b}\}_{k\geq0})_{n}=(P^{[d]}(x^{d})\cdot u)_{dn+b}=0$ for all $n\geq0$.
\end{proof}

\begin{theorem}[Skolem--Mahler--Lech]\label{sml0}
For any linear recurrence sequence $\{x_{n}\}_{n\geq0}$ of complex numbers, the set $\{n\in\BN\mid x_{n}=0\}$ is a finite union of arithmetic progressions.
\end{theorem}

\begin{corollary}\label{coset}
Let $\{u_{n}\}_{n\geq0}$ be a linear recurrence sequence in an abelian group $M$, let $M_{0}\subseteq M$ be a subgroup and let $b\in M$. Then the set $\{n\in\BN\mid u_{n}\in b+M_{0}\}$ is a finite union of arithmetic progressions.
\end{corollary}

\begin{proof}
Let $v_{n}$ be the image of $u_{n}-b$ in $M/M_{0}$. By Lemma \ref{lrsbasic}(1)(3), $\{v_{n}\}_{n\geq0}$ is a linear recurrence sequence, and by Lemma \ref{lrsbasic}(2), it is contained in a finitely generated subgroup $\Omega$ of $M/M_{0}$. Fix an isomorphism $\Omega\cong\Omega_{\rm tor}\oplus\BZ^{s}$ and let $(v_{n,0},v_{n,1},\dots,v_{n,s})\in\Omega_{\rm tor}\times\BZ^{s}$ be the coordinates of $v_{n}$. By Lemma \ref{lrsbasic}(1), these coordinates are linear recurrence sequences in $\Omega_{\rm tor}$ and in $\BZ$, respectively. The set $\{n\in\BN\mid v_{n,0}=0\}$ is a finite union of arithmetic progressions by Lemma \ref{lrsbasic}(5), and so is $\{n\in\BN\mid v_{n,i}=0\}$ for every $1\leq i\leq s$ by Theorem \ref{sml0}. Since the intersection of two arithmetic progressions is either empty or an arithmetic progression, the set $\{n\in\BN\mid u_{n}\in b+M_{0}\}=\{n\in\BN\mid v_{n}=0\}$ is a finite union of arithmetic progressions.
\end{proof}

We shall use the following theorem of Laurent on polynomial-exponential equations.

\begin{theorem}[Laurent, see {\cite[Theorem 7.1]{MR2009831}}]\label{laurentthm}
Let $r\geq1$ be an integer and let $J$ be a finite set. For each $i\in J$, let $\chi_{i}\colon\BZ^{r}\to\CC^{*}$ be a group homomorphism and let $P_{i}\in\CC[x_{1},\dots,x_{r}]$ be a nonzero polynomial. Suppose that the subgroup
$$
H_{J}\colonequals\{h\in\BZ^{r}\mid \chi_{i}(h)=\chi_{i'}(h)\text{ for all }i,i'\in J\}
$$
is trivial. Then there are only finitely many $h\in\BZ^{r}$ which are \emph{non-degenerate solutions} of the equation $\sum_{i\in J}P_{i}(h)\chi_{i}(h)=0$, i.e. such that $\sum_{i\in J}P_{i}(h)\chi_{i}(h)=0$ and $\sum_{i\in J'}P_{i}(h)\chi_{i}(h)\neq0$ for every nonempty proper subset $J'\subsetneq J$.
\end{theorem}

The following elementary lemma will be used to deal with the arithmetic progressions in Proposition \ref{ml} below.

\begin{lemma}\label{ineq}
Let $N,s,s'\geq0$ be integers. Let $\ell_{0},\ell_{1},\dots,\ell_{s},m_{1},\dots,m_{s'}$ be linear forms in $x=(x_{1},\dots,x_{N})$ with integer coefficients, let $b_{1},\dots,b_{s},c_{1},\dots,c_{s'}$ be integers, and let $e_{1},\dots,e_{s'}$ be positive integers. Let $C\subseteq\BZ^{N}$ be the set of integer solutions of the system
\begin{align}\label{ineqsys}
\ell_{j}(x)\geq b_{j}\quad(1\leq j\leq s),\qquad m_{k}(x)\equiv c_{k}\pmod{e_{k}}\quad(1\leq k\leq s').
\end{align}
Then $\ell_{0}(C)=\{\ell_{0}(x)\mid x\in C\}$ is a finite union of sets of the form $\{a+dk\mid k\in\BN\}$ with $a,d\in\BZ$.
\end{lemma}

Note that a set of the form $\{a+dk\mid k\in\BN\}$ with $a,d\in\BZ$ which is contained in $\BN$ is an arithmetic progression, since then $a\geq0$ and $d\geq0$. In the proof below, we call a set of this form a \emph{progression}. Clearly, the intersection of a progression with an interval of $\BZ$, its image under a translation $y\mapsto y+\beta$ ($\beta\in\BZ$), and its image under the map $y\mapsto y/a'$ if it is contained in $a'\BZ$ ($a'\in\BZ\backslash\{0\}$), are finite unions of progressions.

\begin{proof}
The idea is to move along a direction on which $\ell_{0}$ is constant until one of the inequalities becomes an equality up to a bounded error; then we can eliminate one variable. Congruences are included in the statement because they appear in this elimination.

We argue by induction on $N$. If $N=0$, then $\ell_{0}(C)\subseteq\{0\}$. Let $N\geq1$, and put $e=e_{1}\cdots e_{s'}$. We may assume $\ell_{0}\neq0$.

\emph{Step 1.} Suppose that every $\ell_{j}$ ($1\leq j\leq s$) is a rational multiple of $\ell_{0}$ (this includes the case $s=0$). If $\ell_{j}=\lambda\ell_{0}$ with $\lambda\in\BQ$, then the inequality $\ell_{j}(x)\geq b_{j}$ means that $\ell_{0}(x)$ lies in a certain interval of $\BZ$ (namely $\ell_{0}(x)\geq b_{j}/\lambda$ if $\lambda>0$, $\ell_{0}(x)\leq b_{j}/\lambda$ if $\lambda<0$, and $\BZ$ or $\emptyset$ if $\lambda=0$). Hence $\ell_{0}(C)=\ell_{0}(C_{0})\cap I$ for an interval $I$ of $\BZ$, where $C_{0}$ is the set of solutions of the congruences alone. Whether $x$ satisfies the congruences only depends on $x$ modulo $e$, so $C_{0}$ is a finite union of sets of the form $\rho+e\BZ^{N}$ with $\rho\in\BZ^{N}$. If $g$ is the greatest common divisor of the coefficients of $\ell_{0}$, then $\ell_{0}(\rho+e\BZ^{N})=\{\ell_{0}(\rho)+egk\mid k\in\BN\}\cup\{\ell_{0}(\rho)-egk\mid k\in\BN\}$, and we are done.

\emph{Step 2.} Otherwise, renumbering the inequalities, we may assume that $\ell_{1}$ is not a rational multiple of $\ell_{0}$. Then there exists $v\in\BZ^{N}$ with $\ell_{0}(v)=0$ and $\ell_{1}(v)\neq0$: otherwise $\ell_{1}$ vanishes on all integer solutions of $\ell_{0}=0$, hence on all rational solutions, which forces $\ell_{1}$ to be a rational multiple of $\ell_{0}$. Replacing $v$ by $\pm ev$, we may assume that $v\in e\BZ^{N}$ and $\ell_{1}(v)<0$.

Let $x\in C$. For every $\lambda\in\BN$, the point $x+\lambda v$ still satisfies the congruences in (\ref{ineqsys}), and $\ell_{0}(x+\lambda v)=\ell_{0}(x)$. Since $\ell_{1}(x+\lambda v)=\ell_{1}(x)+\lambda\ell_{1}(v)<b_{1}$ for $\lambda$ large, there is a largest $\lambda\in\BN$ such that $x+\lambda v\in C$; put $x'=x+\lambda v$. As $x'+v\notin C$, there exists $j$ (not necessarily equal to $1$) such that $\ell_{j}(x')\geq b_{j}>\ell_{j}(x')+\ell_{j}(v)$. Hence $\ell_{j}(v)<0$ and $\ell_{j}(x')=b_{j}+c$ for some integer $0\leq c<-\ell_{j}(v)$. Since $\ell_{0}(x')=\ell_{0}(x)$, we obtain that $\ell_{0}(C)$ is the union of the sets $\ell_{0}(C_{j,c})$, where $j$ runs through the indices with $\ell_{j}(v)<0$, $c$ runs through the integers with $0\leq c<-\ell_{j}(v)$, and $C_{j,c}$ is the set of $x\in C$ with $\ell_{j}(x)=b_{j}+c$.

\emph{Step 3.} It remains to show that each $\ell_{0}(C_{j,c})$ is a finite union of progressions. Write $\ell_{j}(x)=a_{1}x_{1}+\dots+a_{N}x_{N}$; renumbering the variables, we may assume $a_{N}\neq0$. Write $x=(y,x_{N})$ with $y=(x_{1},\dots,x_{N-1})$. The equation $\ell_{j}(x)=b_{j}+c$ determines $x_{N}$ by
$$
|a_{N}|\,x_{N}=\pm\left(b_{j}+c-a_{1}x_{1}-\dots-a_{N-1}x_{N-1}\right),
$$
and $x_{N}$ is an integer if and only if $a_{1}x_{1}+\dots+a_{N-1}x_{N-1}\equiv b_{j}+c\pmod{|a_{N}|}$. Multiplying each inequality $\ell_{i}(x)\geq b_{i}$ by $|a_{N}|$, each congruence $m_{k}(x)\equiv c_{k}\pmod{e_{k}}$ by $|a_{N}|$ (which gives an equivalent congruence modulo $|a_{N}|e_{k}$), and substituting $|a_{N}|x_{N}$ by the above expression, we see that $x\mapsto y$ is a bijection from $C_{j,c}$ onto the set $C'\subseteq\BZ^{N-1}$ of integer solutions of a system of the form (\ref{ineqsys}) in $N-1$ variables. Moreover, $|a_{N}|\,\ell_{0}(x)=\ell'_{0}(y)+\beta$ for some linear form $\ell'_{0}$ in $y$ with integer coefficients and some $\beta\in\BZ$. By the induction hypothesis, $\ell'_{0}(C')$ is a finite union of progressions, hence so is $|a_{N}|\,\ell_{0}(C_{j,c})=\ell'_{0}(C')+\beta$, and therefore so is $\ell_{0}(C_{j,c})$.
\end{proof}

\begin{proposition}\label{ml}
Let $I=I_{0}\sqcup I_{1}\sqcup\dots\sqcup I_{m}$ be a disjoint union of finitely many finite sets. Let $s\geq1$ be an integer. For each $i\in I$, suppose given nonzero complex numbers $\alpha_{i1},\dots,\alpha_{is}$ and complex numbers $c_{i1},\dots,c_{is}$. Let $A_{0},A_{1},\dots,A_{m}\subseteq\BN$ be finite unions of arithmetic progressions. Then the set of $n_{0}\in A_{0}$ such that there exist $n_{1}\in A_{1},\dots,n_{m}\in A_{m}$ satisfying the system of equations
\begin{align}\label{mleq}
\sum_{j=0}^{m}\sum_{i\in I_{j}}c_{ik}\cdot\alpha_{ik}^{n_{j}}=0,\quad \forall\, 1\leq k\leq s,
\end{align}
is a finite union of arithmetic progressions. In particular (taking $A_{0}=\dots=A_{m}=\BN$), among all solutions in natural integers of the system (\ref{mleq}), the set of possible values of $n_{0}$ is a finite union of arithmetic progressions.
\end{proposition}

\begin{proof}
For $i\in I$, let $j(i)$ be the index such that $i\in I_{j(i)}$.

\emph{Step 1: the set $\Sigma\subseteq\BZ^{m+1}$ of all integer solutions $\mathbf{n}=(n_{0},\dots,n_{m})$ of (\ref{mleq}) is a finite union of cosets of subgroups of $\BZ^{m+1}$.} Since the intersection of two cosets of subgroups is either empty or a coset of a subgroup, it suffices to treat a single equation, say $k=1$; we drop the index $k$, and we may assume that $c_{i}\neq0$ for all $i$. For a subset $J\subseteq I$, let $\Sigma_{J}$ be the set of $\mathbf{n}\in\BZ^{m+1}$ which are non-degenerate solutions (in the sense of Theorem \ref{laurentthm}) of $\sum_{i\in J}c_{i}\alpha_{i}^{n_{j(i)}}=0$, and put
$$
H_{J}=\{\mathbf{h}\in\BZ^{m+1}\mid \alpha_{i}^{h_{j(i)}}=\alpha_{i'}^{h_{j(i')}}\text{ for all }i,i'\in J\}.
$$
For every solution $\mathbf{n}$, choose a partition $I=J_{1}\sqcup\dots\sqcup J_{t}$ with the maximal number of blocks such that $\sum_{i\in J_{l}}c_{i}\alpha_{i}^{n_{j(i)}}=0$ for every $l$; then $\mathbf{n}\in\Sigma_{J_{l}}$ for every $l$. Hence $\Sigma$ is the union, over all partitions $I=J_{1}\sqcup\dots\sqcup J_{t}$, of the sets $\Sigma_{J_{1}}\cap\dots\cap\Sigma_{J_{t}}$. Thus it suffices to show that each $\Sigma_{J}$ is a finite union of cosets of $H_{J}$.

If $\mathbf{n}\in\Sigma_{J}$ and $\mathbf{h}\in H_{J}$, with common value $\zeta=\alpha_{i}^{h_{j(i)}}$ ($i\in J$), then every partial sum over $J'\subseteq J$ evaluated at $\mathbf{n}+\mathbf{h}$ equals $\zeta$ times that evaluated at $\mathbf{n}$; hence $\Sigma_{J}+H_{J}=\Sigma_{J}$. Let $W\subseteq\BZ^{m+1}$ be a complement of the saturation $(H_{J}\otimes\BQ)\cap\BZ^{m+1}$ of $H_{J}$. Then $W\cap H_{J}=0$ and $W+H_{J}$ has finite index in $\BZ^{m+1}$; let $\mathcal{R}$ be a finite set of representatives of $\BZ^{m+1}/(W+H_{J})$. For each $\mathbf{r}\in\mathcal{R}$, the elements $\mathbf{w}\in W$ with $\mathbf{r}+\mathbf{w}\in\Sigma_{J}$ are exactly the non-degenerate solutions in $W\cong\BZ^{\rank W}$ of the equation $\sum_{i\in J}(c_{i}\alpha_{i}^{r_{j(i)}})\alpha_{i}^{w_{j(i)}}=0$, and the corresponding subgroup $\{\mathbf{w}\in W\mid \alpha_{i}^{w_{j(i)}}=\alpha_{i'}^{w_{j(i')}}\ \forall\, i,i'\in J\}=W\cap H_{J}$ is trivial. By Theorem \ref{laurentthm}, there are only finitely many such $\mathbf{w}$. Since $\Sigma_{J}$ is stable under $H_{J}$, it is a finite union of cosets of $H_{J}$.

\emph{Step 2: conclusion.} Fix one of the cosets $\mathbf{u}+\Lambda$ in Step 1. The subgroup $\Lambda$ of $\BZ^{m+1}$ is free; let $v_{1},\dots,v_{r}$ be a basis of $\Lambda$, so that the points of $\mathbf{u}+\Lambda$ are $\mathbf{u}+t_{1}v_{1}+\dots+t_{r}v_{r}$ with $t=(t_{1},\dots,t_{r})\in\BZ^{r}$. Their coordinates are of the form $n_{j}=\beta_{j}+\ell_{j}(t)$ ($0\leq j\leq m$), where $\beta_{j}\in\BZ$ and the $\ell_{j}$ are linear forms in $t$ with integer coefficients. Each $A_{j}$ is a finite union of arithmetic progressions $\{a+dk\mid k\in\BN\}$, and $n_{j}$ lies in such a progression if and only if $n_{j}\geq a$ and $n_{j}\equiv a\pmod{d}$ (if $d>0$), resp. $n_{j}\geq a$ and $-n_{j}\geq-a$ (if $d=0$). Choosing one such progression for each $0\leq j\leq m$, the set of $n_{0}$ in question is of the form $\beta_{0}+\ell_{0}(C)$, where $C\subseteq\BZ^{r}$ is the set of integer solutions of a system of the form (\ref{ineqsys}). By Lemma \ref{ineq}, it is a finite union of sets of the form $\{a+dk\mid k\in\BN\}$ with $a,d\in\BZ$; since it is contained in $\BN$, it is a finite union of arithmetic progressions. Taking the union over all cosets and all choices of progressions completes the proof.
\end{proof}

\begin{proposition}\label{laurent1}
Let $I=I_{0}\sqcup I_{1}\sqcup\dots\sqcup I_{m}$ be a disjoint union of finitely many finite sets. For each $i\in I$, suppose given a nonzero complex number $\alpha_{i}$ and a nonzero polynomial $P_{i}(x)\in\CC[x]$. Let $\Lambda\subseteq\BR_{>0}$ be a subgroup such that $\lambda^{r}\in\Lambda$ for all $\lambda\in\Lambda$ and $r\in\BQ$ (for example, $\Lambda=p^{\BQ}$ for a prime number $p$). Assume that $|\alpha_{i}|\in\Lambda$ for every $i\in I\backslash I_{0}$, and that $P_{i}(x)$ is constant for every $i\in I\backslash I_{0}$ such that $\alpha_{i}$ is a root of unity. Let $I_{00}\colonequals\{i\in I_{0}\mid |\alpha_{i}|\notin\Lambda\}$. Then, for every $(m+1)$-tuple $(n_{0},\dots,n_{m})\in\BZ^{m+1}$ satisfying
\begin{align}\label{souslemme}
\sum_{j=0}^{m}\sum_{i\in I_{j}}P_{i}(n_{j})\alpha_{i}^{n_{j}}=0,
\end{align}
whenever $n_{0}$ is sufficiently large, we have
\begin{align}\label{i0}
\sum_{i\in I_{00}}P_{i}(n_{0})\alpha_{i}^{n_{0}}=0.
\end{align}
\end{proposition}
\begin{proof}
The idea is to split a solution into minimal vanishing subsums. If such a subsum involves both an index in $I_{00}$ and an index outside $I_{00}$, then the assumptions on absolute values force the corresponding group $H_{J}$ in Theorem \ref{laurentthm} to be trivial, so that this can only happen for finitely many values of $n_{0}$.

For $i\in I$, let $j(i)$ be the index such that $i\in I_{j(i)}$. Let $I'\subseteq I\backslash I_{0}$ be the set of indices $i$ such that $\alpha_{i}$ is a root of unity, and let $e\geq1$ be an integer such that $\alpha_{i}^{e}=1$ for all $i\in I'$. For $i\in I'$, the term $P_{i}(n_{j(i)})\alpha_{i}^{n_{j(i)}}$ only depends on $n_{j(i)}$ modulo $e$, since $P_{i}$ is constant. Dividing $\BZ^{m+1}$ into finitely many classes according to the residues of $n_{1},\dots,n_{m}$ modulo $e$ and treating each class separately, we may replace these terms by constants, viewed as new terms in $I_{0}$ with $\alpha=1$ (and dropping those which vanish). Since $|1|=1\in\Lambda$, this does not change $I_{00}$. Thus we may assume that no $\alpha_{i}$ with $i\in I\backslash I_{0}$ is a root of unity.

Let $(n_{0},n_{1},\dots,n_{m})\in\BZ^{m+1}$ be a solution of (\ref{souslemme}). Choose a partition $I=J_{1}\sqcup\dots\sqcup J_{k}$ with the maximal number of blocks such that for every $1\leq l\leq k$, we have
\begin{align}\label{jl}
\sum_{j=0}^{m}\sum_{i\in I_{j}\cap J_{l}}P_{i}(n_{j})\alpha_{i}^{n_{j}}=0.
\end{align}
Then for every $l$, no nonempty proper partial sum of (\ref{jl}) vanishes. If for every $1\leq l\leq k$, we have $J_{l}\subseteq I_{00}$ or $J_{l}\cap I_{00}=\emptyset$, then summing (\ref{jl}) over all $l$ such that $J_{l}\subseteq I_{00}$ gives (\ref{i0}).

Now suppose that some block, say $J\colonequals J_{1}$, has nonempty intersection with both $I_{00}$ and $I\backslash I_{00}$. Put $S\colonequals\{j\mid 0\leq j\leq m,\; I_{j}\cap J\neq\emptyset\}$. Then $0\in S$, and $(n_{j})_{j\in S}$ is a non-degenerate solution of the equation $\sum_{i\in J}P_{i}(n_{j(i)})\alpha_{i}^{n_{j(i)}}=0$ in the variables $(n_{j})_{j\in S}\in\BZ^{S}$. We claim that the corresponding subgroup
$$
H_{J}=\{(h_{j})_{j\in S}\in\BZ^{S}\mid \alpha_{i}^{h_{j(i)}}=\alpha_{i'}^{h_{j(i')}}\text{ for all }i,i'\in J\}
$$
is trivial. Let $(h_{j})_{j\in S}\in H_{J}$, and let $\zeta$ be the common value of the $\alpha_{i}^{h_{j(i)}}$ ($i\in J$). Take $i_{0}\in J\cap I_{00}$ and $i_{1}\in J\backslash I_{00}$. Then $|\alpha_{i_{0}}|\notin\Lambda$, while $|\alpha_{i_{1}}|\in\Lambda$ (by the definition of $I_{00}$ if $i_{1}\in I_{0}$, and by hypothesis otherwise). If $j(i_{1})=0$, then $|\alpha_{i_{0}}|^{h_{0}}=|\alpha_{i_{1}}|^{h_{0}}$ and $|\alpha_{i_{0}}|\neq|\alpha_{i_{1}}|$, so $h_{0}=0$. If $j(i_{1})\neq0$, then $|\alpha_{i_{0}}|^{h_{0}}=|\alpha_{i_{1}}|^{h_{j(i_{1})}}\in\Lambda$, so again $h_{0}=0$, since otherwise $|\alpha_{i_{0}}|=(|\alpha_{i_{1}}|^{h_{j(i_{1})}})^{1/h_{0}}\in\Lambda$. Hence $\zeta=\alpha_{i_{0}}^{h_{0}}=1$. For every $j\in S\backslash\{0\}$, pick $i\in J\cap I_{j}$; then $\alpha_{i}^{h_{j}}=\zeta=1$ and $\alpha_{i}$ is not a root of unity, so $h_{j}=0$. This proves the claim. By Theorem \ref{laurentthm}, the above equation has only finitely many non-degenerate solutions $(n_{j})_{j\in S}$; in particular, $n_{0}$ is bounded.

Since there are only finitely many pairs consisting of a partition of $I$ and one of its blocks, when $n_{0}$ is sufficiently large, every block $J_{l}$ of the chosen partition satisfies either $J_{l}\subseteq I_{00}$ or $J_{l}\cap I_{00}=\emptyset$, and hence (\ref{i0}) holds.
\end{proof}

\subsection{The Mordell--Lang theorems in positive characteristic}

In this subsection, we recall Hrushovski's theorem and Moosa--Scanlon's theorem towards the Mordell--Lang problem in positive characteristic. They play a crucial role in our work, as well as other works that study the $p$DML problem for semi-abelian varieties \cite{Ghi19,MR4223436,MR4903127}.

We first recall the main theorem of \cite{MR1333294}. We will use it to reduce the problem to the isotrivial case, i.e. the case that the ambient semi-abelian variety is defined over a finite field.

\begin{theorem}[{\cite[Theorem 1.1]{MR1333294}}]\label{Hrupml}
Let $G$ be a semi-abelian variety over an algebraically closed field $K$ of characteristic $p>0$. Let $X\subseteq G$ be a closed subvariety and let $\Gamma\subseteq G(K)$ be a finitely generated subgroup. If $X(K)\cap\Gamma$ is dense in $X$, then there exist

$\bullet$ a semi-abelian subvariety $G_{1}\subseteq G$,

$\bullet$ a semi-abelian variety $G_{0}$ over a finite subfield $\mathbb{F}_{q}\subseteq K$,

$\bullet$ a geometrically integral closed subvariety $X_{0}\subseteq G_{0}$,

$\bullet$ a surjective algebraic group homomorphism $f:G_{1}\rightarrow G_{0}\times_{\mathbb{F}_{q}}K$, and

$\bullet$ a point $x_{0}\in G(K)$

such that $X=x_{0}+f^{-1}(X_{0}\times_{\mathbb{F}_{q}}K)$ as a closed subset of $G$.
\end{theorem}

Next, we recall \cite[Theorem B]{MS04} concerning the form of the intersection set of a closed subset and a Frobenius invariant finitely generated subgroup in an isotrivial semi-abelian variety. Firstly, we introduce the definition of ``$F$-sets".

\begin{definition}\label{Fset}
Let $G$ be a semi-abelian variety over an algebraically closed field $K$ of characteristic $p>0$ which is defined over a finite field $\mathbb{F}_{q}$. Let $F=\mathrm{Frob}_{q}$ be the Frobenius endomorphism of $G$ and let $\Gamma\subseteq G(K)$ be a finitely generated subgroup.
\begin{enumerate}
\item
An $F$-\emph{set} is a subset of $G(K)$ of the form $\{\alpha_0+\sum\limits_{i=1}^{d}F^{kn_i}(\alpha_{i})|\ n_1,\dots,n_d\in\mathbb{N}\}$ where $k,d\in\mathbb{Z}_{+}$ and $\alpha_{0},\alpha_{1},\dots,\alpha_{d}\in G(K)$. An $F$-\emph{set in} $\Gamma$ is an $F$-set which is contained in $\Gamma$.

\item
An $F$-\emph{normal set in} $\Gamma$ is a finite union of sets of the form $S+\Lambda$ where $S$ is an $F$-set in $\Gamma$ and $\Lambda\subseteq\Gamma$ is a subgroup.
\end{enumerate}
\end{definition}

\begin{theorem}[{\cite[Theorem B]{MS04}}]\label{MSpml}
Let $G$ be a semi-abelian variety over an algebraically closed field $K$ of characteristic $p>0$ which is defined over a finite field $\mathbb{F}_{q}$. Let $F=\mathrm{Frob}_{q}$ be the Frobenius endomorphism of $G$. Let $\Gamma\subseteq G(K)$ be a finitely generated $F$-\emph{invariant} subgroup and let $X\subseteq G$ be a closed subset. Then $X\cap\Gamma$ is an $F$-normal set in $\Gamma$.
\end{theorem}

\section{Counterexamples to Conjecture \ref{dml} in positive characteristic}\label{fanli}

In this section, we collect the known counterexamples of the $p$DML problem, try to find out their cohomological Lyapunov multipliers, and compare with Conjecture \ref{multiplier-pdml}. In particular, in part 2 of subsection \ref{newmech}, we propose a new mechanism of counterexamples. It fits with the statement of Conjecture \ref{multiplier-pdml} very well.

We shall focus on ``primitive" counterexamples. Indeed, if a dynamical system admits a factor which is a counterexample, then in general itself can serve as a counterexample as well. It turns out that in such primitive examples, all cohomological Lyapunov multipliers tend to be rational powers of $p$.

The base field of this section is $K=\ol{\BF_p(t)}$.

\subsection{Zero entropy examples}\label{entropie}

Through the works \cite{Der,MR4223436,MR4903127,arXiv2504.01563v2}, in positive characteristic, many counterexamples of Conjecture \ref{dml} have been found. Most of them come from algebraic groups, as in principle we can only write down the general term formula for such dynamical systems. But we would like to observe from a dynamical point of view: most of them are of zero entropy.

The most classical counterexample is as follows. See \cite[Example 3.4.5.1]{MR3468757}.

\begin{example}\label{2-1}
Let $X=\BG_{m}^{2}$ and let $f\colon X\to X$ be the translation by $(t+1,t)$; i.e. $f(x,y)=((t+1)x,ty)$. Let $V=\{(x,y)\in X\mid x=y+1\}$ and let $x_{0}=(1,1)\in X(K)$. Then the return set $\{n\in\BN\mid f^{n}(x_{0})\in V\}$ equals $\{p^{m}\mid m\in\BN\}$.
\end{example}

The dynamical system above is a translation of a torus. From the dynamical point of view, such systems have the lowest complexity and they are called ``bounded-degree self-maps". Roughly speaking, bounded-degree self-maps come from translations of algebraic groups and the $p$DML problem for them is completely solved in \cite{MR4903127}. The return sets of them are so-called ``widely $p$-normal sets" \cite[Definition 1.1]{MR4903127}. Please see loc. cit. for more information.

In dynamics, a synonym of ``low-complexity" is ``of zero entropy". It means that the first dynamical degree (and hence all of the $i$-th dynamical degrees) of the dynamical system is $1$. This concept is much broader than bounded-degree self-maps and their return sets can be even more complicated. Please see \cite[Section 5]{arXiv2504.01563v2} for more about this. We shall just conclude this subsection by pointing out that in this case, all cohomological Lyapunov multipliers are $1$, which is a rational power of $p$.

\subsection{Examples related to Frobenius}\label{newmech}

This subsection presents two mechanisms to construct counterexamples by using the Frobenius map. The first mechanism is already stated in \cite[Example 5.1(ii)]{arXiv2504.01563v2}, while in loc. cit. only a baby case of the second is given (see \cite[Example 5.4]{arXiv2504.01563v2}). At the end of this subsection, we combine these two mechanisms to provide a counterexample of \cite[Question 58(8)]{arXiv2307.05885}.

\

\noindent\textbf{Mechanism 1: Composing an isotrivial system with the Frobenius.}\medskip

\noindent This mechanism was explained in \cite[Example 5.1(ii)]{arXiv2504.01563v2}; we recall the principle here.

Let $(X,f)$ be an isotrivial dynamical system, i.e. both the variety and the morphism $f\colon X\to X$ are defined over a finite field $\BF_{q}$, and let $V\subseteq X$ be a closed subset which is also defined over $\BF_{q}$. Then $f$ commutes with ${\rm Frob}_{q}\colon X\to X$, and we set $g={\rm Frob}_{q}\circ f$. For every point $x\in X(K)$, we have
$$
\{n\in\BN\mid f^{n}(x)\in V\}=\{n\in\BN\mid g^{n}(x)\in V\}.
$$
Indeed, for every $n\geq0$, we have $g^{n}={\rm Frob}_{q}^n\circ f^{n}$. Hence
$$
g^{n}(x)\in V\Leftrightarrow {\rm Frob}_{q}^n(f^{n}(x))\in V\Leftrightarrow f^{n}(x)\in {\rm Frob}_{q}^{-n}(V)=V
$$
where the last equality follows from $V$ being defined over $\BF_{q}$.

Therefore, $(X,f,V,x)$ is a counterexample of Conjecture \ref{dml} if and only if so is $(X,g,V,x)$. It follows directly from the definition that $\lambda_{i}(g)=q^{i}\lambda_{i}(f)$ for all $0\leq i\leq\dim X$, and hence $\mu_{i}(g)=q\mu_{i}(f)$ for all $1\leq i\leq\dim X$. This shows that composing with the Frobenius does not affect whether a multiplier is a rational power of $p$.

\

\noindent\textbf{Mechanism 2: Replacing $t$ by Frobenius.}\medskip

\noindent Firstly, we recall \cite[Example 5.4]{arXiv2504.01563v2}. Please notice that this example and some related problems had also been investigated in \cite{CGLN26}.

\begin{example}\label{babyex}
Let $X=\BA^2$ and let $f\colon X\to X$ be the map $f(x,y)=(x^p+x,y^p)$. Let $V=\{(x,y)\in X\mid x=y+t\}$ and let $x_{0}=(t,t)\in X(K)$. Then we can calculate that
$$
f^n(x_0)=\left(\sum\limits_{i=0}^{n}\binom{n}{i}t^{p^i},t^{p^n}\right)
$$
and hence the return set $\{n\in\BN\mid f^{n}(x_{0})\in V\}$ equals $\{p^{m}\mid m\in\BN\}$.
\end{example}

We compare this example with Example \ref{2-1}, where the map $f$ is defined as $f(x,y)=((t+1)x,ty)$. We observe that the map here is obtained by ``replacing $t$ by Frobenius", and the form of its general term formula is very similar to that of Example \ref{2-1}. The point is that, both the multiply-by-$t$ map and the Frobenius are elements in $\End(\BG_a)$, and the subrings $\BF_p[t]$ and $\BF_p[\mathrm{Frob}_p]$ of $\End(\BG_a)$ are isomorphic. This is related to the concept ``Drinfeld module of \emph{special} characteristic". See for example, \cite[Subsection 12.1.2]{MR3468757}.

Please notice that the indeterminate $t$ in Examples \ref{2-1} and \ref{babyex} has different meanings. We regard the $t$ in Example \ref{2-1} as the operator ``multiply-by-$t$" and use the Frobenius to replace it in Example \ref{babyex}. But operators need something to act on, and hence we let it still act on the indeterminate ``$t$" in Example \ref{babyex}.

\medskip

We generalize the observation above to gain the second mechanism. Consider an affine automorphism $f\colon \BA^{N}\to\BA^{N}$ defined by
$$
\begin{bmatrix}
x_{1} \\
x_{2} \\
\vdots \\
x_{N}
\end{bmatrix}
\mapsto
\begin{bmatrix}
g_{11}(t) & g_{12}(t) & \cdots & g_{1N}(t) \\
g_{21}(t) & g_{22}(t) & \cdots & g_{2N}(t) \\
\vdots & \vdots & \ddots & \vdots \\
g_{N1}(t) & g_{N2}(t) & \cdots & g_{NN}(t)
\end{bmatrix}
\cdot
\begin{bmatrix}
x_{1} \\
x_{2} \\
\vdots \\
x_{N}
\end{bmatrix}
+
\begin{bmatrix}
h_{1}(t) \\
h_{2}(t) \\
\vdots \\
h_{N}(t)
\end{bmatrix},
$$
a point $x_{0}=(a_{1}(t),\dots,a_{N}(t))\in\BA^N(K)$, and a linear form
$$
L(x_1,\dots,x_N)=u_1(t)x_1+\cdots+u_N(t)x_N+v(t)
$$
where all of the $g_{ij}(t),h_{i}(t),a_i(t),u_i(t),v(t)$ above are polynomials in $\BF_{q}[t]$.

Let $F=\mathrm{Frob}_q$. Then $\BF_q[F]\cong\BF_q[t]$ is a subring of $\End(\BG_a)$ and the elements in it naturally act on $K$. \emph{Replacing} $t$ \emph{by} $F$, we get the induced objects below. We get a surjective morphism $\widetilde{f}\colon\BA^N\to\BA^N$ given by
$$
\begin{bmatrix}
x_{1} \\
x_{2} \\
\vdots \\
x_{N}
\end{bmatrix}
\mapsto
\begin{bmatrix}
g_{11}(F) & g_{12}(F) & \cdots & g_{1N}(F) \\
g_{21}(F) & g_{22}(F) & \cdots & g_{2N}(F) \\
\vdots & \vdots & \ddots & \vdots \\
g_{N1}(F) & g_{N2}(F) & \cdots & g_{NN}(F)
\end{bmatrix}
\cdot
\begin{bmatrix}
x_{1} \\
x_{2} \\
\vdots \\
x_{N}
\end{bmatrix}
+
\begin{bmatrix}
h_{1}(F)(t) \\
h_{2}(F)(t) \\
\vdots \\
h_{N}(F)(t)
\end{bmatrix},
$$
a point $\widetilde{x_0}=(a_{1}(F)(t),\dots,a_{N}(F)(t))$, and a polynomial
$$
\widetilde{L}(x_1,\dots,x_N)=u_1(F)(x_1)+\cdots+u_N(F)(x_N)+v(F)(t).
$$

The general term formulas of $f^n(x_0)$ and $\widetilde{f}^n(\widetilde{x_0})$ are very similar. Indeed, for $n\geq0$, if we write $f^n(x_0)=(a_{1}^{(n)}(t),\dots,a_{N}^{(n)}(t))$ for some polynomials $a_{1}^{(n)},\dots,a_{N}^{(n)}\in\BF_q[t]$, then $\widetilde{f}^n(\widetilde{x_0})=(a_{1}^{(n)}(F)(t),\dots,a_{N}^{(n)}(F)(t))$. As a result, the two return sets
$$
\{n\in\BN\mid f^{n}(x_{0})\in Z(L)\}\quad\text{and}\quad \{n\in\BN\mid \widetilde{f}^{n}(\widetilde{x}_{0})\in Z(\widetilde{L})\}
$$
are identical.

According to \S\ref{entropie}, we know that affine automorphisms of $\BA^N$ provide many counterexamples of Conjecture \ref{dml} in positive characteristic. Therefore, by applying the procedure above, we can gain many counterexamples which have a more complicated dynamical behavior. We give another concrete example. We formulate it as a problem about the zero sets of recurrence sequences, but one can easily translate it back to the DML problem.

\begin{example}
We consider two recurrence sequences $(x_n)_{n\geq0}$ and $(\widetilde{x_n})_{n\geq0}$. They satisfy the relations $x_{n+3}=tx_{n+1}+x_n$ and $\widetilde{x_{n+3}}=\widetilde{x_{n+1}}^p+\widetilde{x_n}$, respectively. Fix the initial terms $(x_0,x_1,x_2)=(3,0,2t)$ and $(\widetilde{x_0},\widetilde{x_1},\widetilde{x_2})=(3t,0,2t^p)$. One can check that
$$
\{p^m\mid m\in\BN\}\subseteq\{n\in\BN\mid x_n=0\}=\{n\in\BN\mid\widetilde{x_n}=0\}
$$
and this common zero set does not contain any infinite arithmetic progression.
\end{example}

\medskip

Now we investigate the cohomological Lyapunov multipliers of the induced dynamical system $\widetilde{f}$. This map is the composition of an endomorphism of $\BG_a^N$ with a translation. Same as in Lemma \ref{weil}(1), the translation does not affect the values of multipliers, and hence we may focus on the endomorphism part.

We regard the polynomials $g_{ij}(t)$ as elements in $\BF_q((t^{-1}))$. We normalize the non-archimedean absolute value $|\cdot|$ on $\BF_q((t^{-1}))$ such that $|t|=q$. Let $\rho_1,\dots,\rho_N$ be the eigenvalues of the matrix $(g_{ij}(t))_{N\times N}$ in $\ol{\BF_q((t^{-1}))}$. Since the absolute value $|\cdot|$ can be uniquely extended to $\ol{\BF_q((t^{-1}))}$, we can talk about the absolute values $|\rho_1|,\dots,|\rho_N|$. Suppose $|\rho_1|\geq|\rho_2|\geq\cdots\geq|\rho_N|$.

The setting here is quite similar to the problem for torus Lemma \ref{et}(2). We leave the proof of
$$
\mu_i(\widetilde{f})=|\rho_i|\quad\text{for every }1\leq i\leq N
$$
to the interested readers. Then every multiplier of $\widetilde{f}$ is indeed a \emph{rational} power of $p$.

Besides the connections with the Drinfeld module, we would like to point out that this mechanism was directly motivated by the group $\Aut_F(\BA^2)$ in \cite[Subsection 1.2]{Abb}. Same as \cite{CGLN26}, this reference studies the problem of ``intersection of orbits", which has a close relationship with the DML problem. It is also worth mentioning that the Zariski dense orbit conjecture of the endomorphisms introduced here has been studied in \cite{GS23}.

\

At the end of this Section, we use the mechanisms introduced above to give a counterexample of \cite[Question 58(8)]{arXiv2307.05885}. We first briefly recall the related story.

In \cite{MR4745748}, the second author showed that over a positive characteristic valuation field, an endomorphism $f$ of the projective space satisfy Conjecture \ref{dml} if it is a ``totally inseparable lifting of Frobenius". This condition amounts to saying that $f$ is the composition of the Frobenius with a lifting of Frobenius. We used to believe that the ``totally inseparable" part is the key while the ``lifting of Frobenius" part is just a technical condition. This leads to the following question.

\begin{question}[{\cite[Question 58(8)]{arXiv2307.05885}}]
Let $g:\BP^N\to\BP^N$ be a surjective morphism. Then does $f=g\circ\mathrm{Frob}_p$ have to satisfy Conjecture \ref{dml}?
\end{question}

The mechanisms in this section provide the following example, which negatively answers the question above. We consider an endomorphism of $\BA^3$ but please notice that it can be naturally extended to $\BP^3$ (when the characteristic $p>2$).

\begin{example}
Let $g\colon\BA^{3}\to\BA^{3}$ be the morphism defined by $(x,y,z)\mapsto (2x^{p}+x,y^{p}+y,z^{p})$. Let $x_{0}=(t,t,t)$ and $V=\{(x,y,z)\in\BA^{3}\mid x=y+z\}$. Denote $f=g\circ\mathrm{Frob}_p$. Then one computes that $\{n\in\BN\mid f^{n}(x_{0})\in V\}=\{n\in\BN\mid g^{n}(x_{0})\in V\}=\{p^{m}\mid m\in\BN\}$.
\end{example}

This shows that in \cite{MR4745748}, the technical condition ``lifting of Frobenius" is indeed crucial and cannot be dropped. We find this situation similar to that of \cite[Corollary 12.1.7.1]{MR3468757}, which in positive characteristic proves Conjecture \ref{dml} for certain endomorphisms of $\BA^N$ defined by coordinate-wise action of Drinfeld modules of \emph{generic} characteristic.

\section{Proof of Theorem \ref{main}}\label{section4}

\noindent In this section we prove Theorem \ref{main}, i.e. that Conjecture \ref{multiplier-pdml} holds for semi-abelian varieties.

Throughout this section, we fix a semi-abelian variety $G$ (with identity element $0$) over an algebraically closed field $K$ and a dominant $K$-morphism $f\colon G\to G$. We write the group law on $G$ additively, denoted $+\colon G\times G\to G$. We say that $f$ is an \emph{endomorphism of $G$} if $f(0)=0$. This is equivalent to $f$ being an endomorphism of $G$ in the category of $K$-algebraic groups.

\subsection{Reduction to linear recurrence sequences of points}

\noindent In this subsection, we assume that ${\rm char}\, K=p>0$ and $f$ has at most one cohomological Lyapunov multiplier that is a rational power of $p$. We will reduce Theorem \ref{main} to two problems (Proposition \ref{simple}, \ref{recurrence}) concerning linear recurrence sequences of points. For convenience, we first introduce the following definitions.

\begin{definition}\label{bon}
Let $p$ be a prime number. A monic polynomial $P$ with integer coefficients is called \emph{$p$-simple} if every root of $P$ whose absolute value is a rational power of $p$ is simple. If moreover $P$ has at most one such root (counted with multiplicity), and this root (if it exists) equals $1$, then $P$ is called \emph{$p$-good}. If in addition this root does not exist, $P$ is called \emph{$p$-excellent}.
\end{definition}
It follows directly from the definition that if $P(x)$ is $p$-excellent, then $P(x)(x-1)$ is $p$-good.

\begin{definition}\label{linear}
We apply Definition \ref{lrs} to sequences of points $\{x_{n}\}_{n\geq0}\subseteq G(K)$; as there, for $P\in\BZ[x]$ we write $P\cdot x_{n}$ for the $n$-th term of the sequence $P\cdot\{x_{n}\}_{n\geq0}$. If $\{x_{n}\}_{n\geq0}$ is annihilated by a $p$-simple (respectively, $p$-good, $p$-excellent) polynomial, we say that $\{x_{n}\}_{n\geq0}$ is a \emph{$p$-simple (respectively, $p$-good, $p$-excellent) sequence}.
\end{definition}

\begin{proposition}\label{simple}
Let $\{x_{n}\}_{n\geq0}\subseteq G(K)$ be a $p$-simple linear recurrence sequence of points. Then for every closed subset $V$ of $G$, the return set $\{n\in\BN\mid x_{n}\in V\}$ is a finite union of arithmetic progressions.
\end{proposition}

\begin{proposition}\label{recurrence}
Let $\{x_{n}\}_{n\geq0}\subseteq G(K)$ be a $p$-good linear recurrence sequence of points. Let $g\in G(K)$ such that the Zariski closure of the subgroup $\BZ\cdot g$ in $G$ has dimension at most $1$. Then for every closed subset $V$ of $G$, the return set $\{n\in\BN\mid ng+x_{n}\in V\}$ is a finite union of arithmetic progressions.
\end{proposition}

We now prove Theorem \ref{main} from Propositions \ref{simple} and \ref{recurrence}. Let $x_{0}\in G(K)$ and let $V$ be a closed subset of $G$. We must show that the return set $\{n\in\BN\mid f^{n}(x_{0})\in V\}$ is a finite union of arithmetic progressions.

Let $f_{0}$ denote the endomorphism of $G$ defined by $g\mapsto f(g)-f(0)$. Let $0\to T\to G\to A\to 0$ be the exact sequence of algebraic groups associated to $G$, where $T$ is a torus and $A$ is an abelian variety. Then $f_{0}$ induces endomorphisms $f_{T},f_{A}$ of $T$ and $A$, respectively. Let $P=P_{f}=P_{f_{T}}P_{f_{A}}\in\BZ[x]$ be the polynomial defined in \S\ref{subsec:endo} (see Lemma \ref{gfp}(1)). By Lemma \ref{gfp}(2), the polynomial $P$ annihilates $f_{0}$. Combined with Lemma \ref{weil}(2), the polynomial $P(x)(x-1)$ annihilates $f$, and hence also the sequence $\{f^{n}(x_{0})\}_{n\geq0}$.

Recall that we assumed that the multiset $\{\mu_{1}(f),\dots,\mu_{\dim G}(f)\}$ contains at most one element that is a rational power of $p$. By Corollary \ref{multset}(2), $P$ has at most 2 roots (counted with multiplicity) whose absolute value is a rational power of $p$. If no such root exists, then $P$ is $p$-excellent, so $P(x)(x-1)$ is $p$-good. In that case, $\{f^{n}(x_{0})\}_{n\geq0}$ is a $p$-good linear recurrence sequence, and Theorem \ref{main} follows from either Proposition \ref{simple} or \ref{recurrence}.

If such a root exists and is not real, let $a$ be such a root. Then $\ol{a}$ is also a root of $P$ with the same absolute value as $a$. Thus $a$ and $\ol{a}$ are all the roots of $P$ whose absolute value is a rational power of $p$. In this case, $P(x)(x-1)$ is $p$-simple. Hence $\{f^{n}(x_{0})\}_{n\geq0}$ is a $p$-simple linear recurrence sequence, and Theorem \ref{main} follows from Proposition \ref{simple}.

Now suppose that $P$ has a real root $a$ whose absolute value is a rational power of $p$. Then there exist integers $k>0$ and $b\geq0$ such that $a^{k}=p^{b}$ (note that $b\geq0$ since $a$ is an algebraic integer). Since $\mu_{i}(f^{k})=\mu_{i}(f)^{k}$ for all $1\leq i\leq\dim G$, the morphism $f^{k}$ also has at most one cohomological Lyapunov multiplier that is a rational power of $p$. Moreover, the return set $\{n\in\BN\mid f^{n}(x_{0})\in V\}$ is the union of the sets $\{j+kn\mid n\in\BN,\ (f^{k})^{n}(f^{j}(x_{0}))\in V\}$ for $0\leq j\leq k-1$. Thus the validity of Theorem \ref{main} for $f^{k}$ implies its validity for $f$. Replacing $f$ by $f^{k}$ (and accordingly $P$ by $P_{f^{k}}$, whose roots are the $k$-th powers of those of $P$, as $(f^{k})_{0}=f_{0}^{k}$), we may assume $k=1$. Then $a=p^{b}$ is an integer.

Let $H$ be the reduced subgroup of $G$ associated to the neutral component of the kernel of the endomorphism $f_{0}-p^{b}\colon G\to G,\, g\mapsto f_{0}(g)-p^{b}\cdot g$. Then $H$ is a semi-abelian subvariety of $G$. We claim that $\dim H=1$.

On the one hand, if $\dim H=0$, i.e. $H$ is trivial, then $f_{0}-p^{b}$ is surjective. Write $P(x)=(x-p^{b})^{c}\cdot P_{1}(x)$, where $c\geq1$ and $P_{1}(p^{b})\neq0$. Since $0=P(f_{0})=P_{1}(f_{0})\circ(f_{0}-p^{b})^{c}$ and $f_{0}-p^{b}$ is surjective, $P_{1}$ annihilates $f_{0}$. By Lemma \ref{gfp}(3), every root of $P$ is then a root of $P_{1}$; in particular, $P_{1}(p^{b})=0$, a contradiction. This proves $\dim H\geq1$.

On the other hand, since $f_{0}(H)=p^{b}H=H$, $f_{0}$ induces an endomorphism $f_{G/H}$ on the semi-abelian quotient $G/H$. By Lemma \ref{zhenghe}, the multiset
$$\{\mu_{1}(f_{0}),\mu_{2}(f_{0}),\dots,\mu_{\dim G}(f_{0})\}$$
equals the disjoint union
$$
\{\mu_{1}([p^{b}]_{H}), \mu_{2}([p^{b}]_{H}),\dots, \mu_{\dim H}([p^{b}]_{H})\}\sqcup\{\mu_{1}(f_{G/H}),\mu_{2}(f_{G/H}),\dots,\mu_{\dim G/H}(f_{G/H})\}.
$$
Note that all $\mu_{i}([p^{b}]_{H})\,(1\leq i\leq\dim H)$ are rational powers of $p$, while at most one of the $\mu_{i}(f_{0})\,(1\leq i\leq\dim G)$ is a rational power of $p$; hence we must have $\dim H\leq1$. This completes the proof of the claim.

Moreover, since $\mu_{1}([p^{b}]_{H})$ is already a rational power of $p$, none of the cohomological Lyapunov multipliers of $f_{G/H}$ is a rational power of $p$. By Corollary \ref{multset}(2) and Lemma \ref{gfp}(2) (applied to $G/H$ and $f_{G/H}$), the polynomial $Q\colonequals P_{f_{G/H}}$ is $p$-excellent and annihilates $f_{G/H}$. Then $Q(f_{0})$ maps $G$ into $H$, on which $f_{0}-p^{b}$ vanishes. Hence the endomorphism $f_{0}$ is annihilated by $Q(x)(x-p^{b})$, and by Lemma \ref{weil}(2), $f$ is annihilated by $Q(x)(x-p^{b})(x-1)$.

If $b>0$, then the polynomial $Q(x)(x-p^{b})(x-1)$ is $p$-simple, which implies that the sequence $\{f^{n}(x_{0})\}_{n\geq0}$ is $p$-simple. In this case Theorem \ref{main} again follows from Proposition \ref{simple}.

Now suppose $b=0$. Set $x_{n}=f^{n}(x_{0})$ and $y_{n}=Q\cdot x_{n}$. Then $Q(x)(x-1)^{2}$ annihilates $\{x_{n}\}_{n\geq0}$, and hence $(x-1)^{2}$ annihilates $\{y_{n}\}_{n\geq0}$. In other words, $y_{n+2}-2y_{n+1}+y_{n}=0$ for all $n\geq0$. Hence $y_{n}=y_{0}+n(y_{1}-y_{0})$ for all $n\geq0$. Write $g=y_{1}-y_{0}\in G(K)$. Then $g$ belongs to the kernel of the endomorphism $f_{0}-1=f_{0}-p^{b}$. Indeed, writing $R(x)=Q(x)(x-1)$, we have $g=y_{n+1}-y_{n}=R\cdot x_{n}$ for all $n\geq0$; since $x_{n+1}=f_{0}(x_{n})+f(0)$ and $R(1)=0$, we get $g=R\cdot x_{n+1}=f_{0}(R\cdot x_{n})=f_{0}(g)$. Since $\BZ\cdot g$ is contained in $\ker(f_{0}-1)$, whose neutral component has dimension $\dim H=1$, the Zariski closure of the subgroup $\BZ\cdot g$ has dimension at most $1$.

Since $Q(1)\neq0$, there exists a point $g'\in G(K)$ such that $Q(1)\cdot g'=g$. Then the sequence $\{x'_{n}=x_{n}-ng'\}_{n\geq0}$ is annihilated by $Q(x)(x-1)$. Indeed,
$$
Q(x)(x-1)\cdot (x'_{n})=Q(x)(x-1)\cdot x_{n}-Q(x)(x-1)\cdot ng'=g-Q(1)\cdot g'=0.
$$
In particular, $\{x'_{n}\}_{n\geq0}$ is a $p$-good linear recurrence sequence. Since $\BZ\cdot g$ is a finite-index subgroup of $\BZ\cdot g'$, the Zariski closure of $\BZ\cdot g'$ also has dimension at most $1$. Applying Proposition \ref{recurrence} to the point $g'\in G(K)$ and the $p$-good sequence $\{x'_{n}\}_{n\geq0}$, Theorem \ref{main} remains valid. This completes the reduction of Theorem \ref{main} to Propositions \ref{simple} and \ref{recurrence}.

Henceforth, we focus on proving Propositions \ref{simple} and \ref{recurrence}. In particular, from now on we may forget the morphism $f\colon G\to G$.

\subsection{The isotrivial case}

\noindent In this subsection we prove Propositions \ref{simple} and \ref{recurrence} when $G$ is defined over $\ol{\BF}_{p}$; the general case will be deduced from this case in the next subsection. So assume that $G$ is defined over $\ol{\BF}_{p}$. Then it is defined over a finite field $\BF_{q}$, where $q$ is a power of $p$. Let $F={\rm Frob}_{q}$ be the Frobenius endomorphism of $G$. We omit the proof of the following well-known lemma.

\begin{lemma}\label{deligne}
For every integer $t>0$, $F^{t}$ is annihilated by a monic polynomial with integer coefficients whose every root is simple and has absolute value equal to a positive rational power of $p$.
\end{lemma}

Let $g\in G(K)$ and $\{x_{n}\}_{n\geq0}$ be as in Proposition \ref{simple} (with $g=0$) or Proposition \ref{recurrence}, and let $V$ be a closed subset of $G$. By Lemma \ref{lrsbasic}(2), $g$ and $\cup_{n\geq0}\{x_{n}\}$ are contained in a finitely generated subgroup $\Gamma_{1}$ of $G(K)$. By Lemma \ref{deligne}, $\BZ[F]\cdot\Gamma_{1}$ is a finitely generated $F$-invariant subgroup of $G(K)$, and we have $\{n\in\BN\mid ng+x_{n}\in V\}=\{n\in\BN\mid ng+x_{n}\in V\cap(\BZ[F]\cdot\Gamma_{1})\}$. By Theorem \ref{MSpml}, $V\cap(\BZ[F]\cdot\Gamma_{1})$ is a finite union of sets of the form
\begin{align}\label{Fnormal}
S=\left\{b+\sum_{i=1}^{k}F^{tn_{i}}(a_{i})+\gamma_{0}\mid n_{1},\dots,n_{k}\in\BN,\gamma_{0}\in \Gamma_{0}\right\}
\end{align}
where $k\geq0,t>0$ are integers, $b,a_{1},\dots,a_{k}\in G(K)$ and $\Gamma_{0}\subseteq G(K)$ is a subgroup. Using this, Propositions \ref{simple} and \ref{recurrence} in the isotrivial case follow from Proposition \ref{sml}(1) and (2) below, respectively.

\begin{proposition}\label{sml}
Suppose that $G$ is defined over a finite field. Let $\{x_{n}\}_{n\geq0}\subseteq G(K)$ be a linear recurrence sequence of points, let $V$ be a closed subset of $G$, and let $g\in G(K)$ be a point. Suppose that \emph{one} of the following two conditions holds:
\begin{enumerate}[label=\normalfont(\arabic*),leftmargin=*]
\item $g=0$, and the sequence $\{x_{n}\}_{n\geq0}$ is $p$-simple.

\item The Zariski closure of $\BZ\cdot g$ has dimension at most $1$, and the sequence $\{x_{n}\}_{n\geq0}$ is $p$-good.
\end{enumerate}
Then the return set $\{n\in\BN\mid ng+x_{n}\in V\}$ is a finite union of arithmetic progressions.
\end{proposition}

\begin{proof}
As explained above, $V\cap(\BZ[F]\cdot\Gamma_{1})$ is a finite union of sets $S\subseteq V$ of the form (\ref{Fnormal}), and the return set $R\colonequals\{n\in\BN\mid ng+x_{n}\in V\}$ is the union of the corresponding sets $R_{S}\colonequals\{n\in\BN\mid ng+x_{n}\in S\}$. Hence it suffices to show that for each such $S$, the set $R_{S}$ is contained in the union of a finite subset of $R_{S}$ and finitely many arithmetic progressions contained in $R$.

The idea of the proof is as follows. Using Proposition \ref{laurent1}, we show that for $n$ sufficiently large, if $ng+x_{n}\in S$, then the part of $x_{n}$ coming from the roots whose absolute values are not rational powers of $p$ vanishes. In case (1), the remaining equations have constant coefficients, and we conclude by Proposition \ref{ml}. In case (2), the remaining part of $x_{n}$ is constant modulo $\Gamma_{0}$ along suitable arithmetic progressions, and we conclude by using that the Zariski closure of $\BZ\cdot g$ has dimension at most $1$.

Fix such an $S$. Let $\Gamma\subseteq G(K)$ be the subgroup generated by $g$, $\{x_{n}\}_{n\geq0}$, $b$ and $F^{tn}(a_{i})\,(n\geq0, 1\leq i\leq k)$. Since $\{x_{n}\}_{n\geq0}$ is a linear recurrence sequence and $F^{t}$ is annihilated by a polynomial $P_{F}$ as in Lemma \ref{deligne}, $\Gamma$ is finitely generated by Lemma \ref{lrsbasic}(2). If $ng+x_{n}\in S$, then $ng+x_{n}-b-\sum_{i=1}^{k}F^{tn_{i}}(a_{i})\in\Gamma\cap\Gamma_{0}$ for some $n_{1},\dots,n_{k}\geq0$. Hence replacing $\Gamma_{0}$ by $\Gamma\cap\Gamma_{0}$ (which shrinks $S$ but does not change $R_{S}$), we may assume $\Gamma_{0}\subseteq\Gamma$. Note that $S+\Gamma_{0}=S$.

Let $\Omega\colonequals\Gamma/\Gamma_{0}$ and fix an isomorphism $\Omega\cong\Omega_{\rm tor}\oplus\BZ^{s}$. For every $n\geq0$, write $x_{n,0}\in\Omega_{\rm tor}$ and $(x_{n,1},\dots,x_{n,s})\in\BZ^{s}$ for the coordinates of the image of $x_{n}$ in $\Omega$. Similarly, write
$$
(g_{0},g_{1},\dots,g_{s}),\ (b_{0},b_{1},\dots,b_{s})\in\Omega_{\rm tor}\times\BZ^{s}
$$
for the coordinates of the images of $g$ and $b$ in $\Omega$, respectively, and
$$
(y_{n,0}^{[j]},y_{n,1}^{[j]},\dots,y_{n,s}^{[j]})\in\Omega_{\rm tor}\times\BZ^{s}
$$
for the coordinates of the image of $F^{tn}(a_{j})$ in $\Omega$, for all $n\geq0$ and $1\leq j\leq k$. Then $ng+x_{n}\in S$ if and only if there exist integers $n_{1},\dots,n_{k}\geq0$ such that
\begin{align}\label{0-2}
ng_{0}+x_{n,0}-b_{0}-\sum_{j=1}^{k}y_{n_{j},0}^{[j]}=0\quad\text{in }\Omega_{\rm tor},
\end{align}
and
\begin{align}\label{s-2}
ng_{i}+x_{n,i}-b_{i}-\sum_{j=1}^{k}y_{n_{j},i}^{[j]}=0\quad\text{for all }1\leq i\leq s.
\end{align}
Let $P$ be a $p$-simple (in case (1)), resp. $p$-good (in case (2)), polynomial annihilating $\{x_{n}\}_{n\geq0}$. By Lemma \ref{lrsbasic}(1), the sequences $\{x_{n,i}\}_{n\geq0}$ are annihilated by $P$, and the sequences $\{y^{[j]}_{n,i}\}_{n\geq0}$ are annihilated by $P_{F}$. Hence by Lemma \ref{lrsbasic}(6), we may write
\begin{align*}
x_{n,i}=P_{1,i}(n)\alpha_{1}^{n}+\dots+P_{m,i}(n)\alpha_{m}^{n},\quad\text{for all }1\leq i\leq s\text{ and all sufficiently large }n,
\end{align*}
and
\begin{align*}
y_{n,i}^{[j]}=Q_{1,i}^{[j]}\gamma_{1}^{n}+\dots+Q_{m',i}^{[j]}\gamma_{m'}^{n},\quad\text{for all }1\leq i\leq s\text{ and }n\geq0,
\end{align*}
where $\alpha_{1},\dots,\alpha_{m}$ are the distinct nonzero roots of $P$, $\gamma_{1},\dots,\gamma_{m'}$ are the roots of $P_{F}$, the $P_{*,i}$ are polynomials, and the $Q_{*,i}^{[j]}$ are complex numbers. Moreover, the absolute value of each $\gamma_{1},\dots,\gamma_{m'}$ is a positive rational power of $p$; in particular, none of them is a root of unity. Then for $n$ sufficiently large, (\ref{s-2}) is equivalent to the following equations for $1\leq i\leq s$:
\begin{align}\label{laurent}
ng_{i}+P_{1,i}(n)\alpha_{1}^{n}+\dots+P_{m,i}(n)\alpha_{m}^{n}-\sum_{j=1}^{k}\left(Q_{1,i}^{[j]}\gamma_{1}^{n_{j}}+\dots+Q_{m',i}^{[j]}\gamma_{m'}^{n_{j}}\right)-b_{i}=0.
\end{align}
Assume without loss of generality that none of the absolute values of $\alpha_{1},\dots,\alpha_{m_{0}}$ is a rational power of $p$, while those of $\alpha_{m_{0}+1},\dots,\alpha_{m}$ all are. Then, in case (1), the polynomials $P_{m_{0}+1,i},\dots,P_{m,i}\,(1\leq i\leq s)$ are constant. In case (2), either $m_{0}=m$, or $m_{0}=m-1$, $\alpha_{m}=1$ and the polynomials $P_{m,i}$ are constants, which we denote by $c_{i}$; if $m_{0}=m$, we put $c_{i}=0$.

In each of the two cases, applying Proposition \ref{laurent1} with $\Lambda=p^{\BQ}$ to (\ref{laurent}) (where $I_{0}$ consists of the terms in the variable $n$, including the term $(ng_{i}-b_{i})\cdot1^{n}$, and $I_{j}$ consists of the terms in the variable $n_{j}$), we obtain that for $n$ sufficiently large, if $ng+x_{n}\in S$, then
\begin{align}\label{m0}
P_{1,i}(n)\alpha_{1}^{n}+\dots+P_{m_{0},i}(n)\alpha_{m_{0}}^{n}=0
\end{align}
for all $1\leq i\leq s$. By Theorem \ref{sml0}, the set $Z$ of natural numbers $n$ satisfying (\ref{m0}) for all $1\leq i\leq s$ is a finite union of arithmetic progressions. By Lemma \ref{lrsbasic}(5), there exist integers $N_{1}\geq0$ and $d_{0}>0$ such that the sequences $\{x_{n,0}\}_{n\geq N_{1}}$ and $\{y^{[j]}_{n,0}\}_{n\geq N_{1}}$ ($1\leq j\leq k$) are periodic with period $d_{0}$. Since the Zariski closure of $\BZ\cdot g$ in $G$ (denoted $\ol{\BZ\cdot g}^{\rm zar}$) has only finitely many irreducible components, by multiplying $d_{0}$ by a suitable positive integer, we may assume that the Zariski closure of $d_{0}\BZ\cdot g$ in $G$ is irreducible. As every arithmetic progression can be decomposed into a finite union of arithmetic progressions whose differences are divisible by $d_{0}$, we may assume that, up to a finite set, $Z$ is the union of finitely many arithmetic progressions $\{a+dl\}_{l\geq0}$ with $d>0$, $d_{0}\mid d$, and $a\geq N_{1}$ large enough so that the above expansions of the $x_{n,i}$ hold for all $n\geq a$.

In case (1), $g=0$ and the $P_{m_{0}+1,i},\dots,P_{m,i}\,(1\leq i\leq s)$ are constant. Hence there is an integer $N_{0}$ such that for $n\geq N_{0}$, we have $n\in R_{S}$ if and only if $n\in Z$ and there exist $n_{1},\dots,n_{k}\in\BN$ satisfying (\ref{0-2}) and
$$
P_{m_{0}+1,i}\alpha_{m_{0}+1}^{n}+\dots+P_{m,i}\alpha_{m}^{n}-\sum_{j=1}^{k}\left(Q_{1,i}^{[j]}\gamma_{1}^{n_{j}}+\dots+Q_{m',i}^{[j]}\gamma_{m'}^{n_{j}}\right)-b_{i}=0,\quad\text{for all }1\leq i\leq s.
$$
By the eventual periodicity of $\{x_{n,0}\}_{n\geq0}$ and $\{y^{[j]}_{n,0}\}_{n\geq0}$, the set of $(n,n_{1},\dots,n_{k})\in\BN^{k+1}$ satisfying (\ref{0-2}) is a finite union of products $A_{0}\times A_{1}\times\dots\times A_{k}$, where each $A_{j}\subseteq\BN$ is either a singleton or an arithmetic progression. Applying Proposition \ref{ml} to each such product, with $A_{0}$ replaced by $A_{0}\cap Z\cap[N_{0},\infty)$, we deduce that $R_{S}\cap[N_{0},\infty)$, and hence $R_{S}$, is a finite union of arithmetic progressions. Since $R_{S}\subseteq R$, this proves case (1).

In case (2), (\ref{m0}) means that $x_{n,i}=c_{i}$ for all $1\leq i\leq s$. Fix one of the arithmetic progressions $\{a+dl\}_{l\geq0}$ above. Since $d_{0}\mid d$ and $a\geq N_{1}$, the coordinate $x_{n,0}$ is also constant for $n=a+dl$ ($l\geq0$). Hence the image of $x_{a+dl}$ in $\Omega$ does not depend on $l$, i.e.
\begin{align}\label{l}
x_{a+dl}\in x_{a}+\Gamma_{0}\quad\text{for all }l\geq0.
\end{align}
Suppose that $a+dl\in R_{S}$ for infinitely many $l$. Let $W$ be the Zariski closure of $S$ in $G$; then $W\subseteq V$, and $W+\Gamma_{0}=W$ since $S+\Gamma_{0}=S$. For each such $l$, (\ref{l}) and $S+\Gamma_{0}=S$ imply that $ag+x_{a}+l\cdot dg\in S\subseteq W$. Moreover, the Zariski closure $Y$ of $d\BZ\cdot g$ in $G$ is a closed subgroup of finite index of $\ol{d_{0}\BZ\cdot g}^{\rm zar}$, which by our assumptions is irreducible of dimension at most $1$; hence $Y=\ol{d_{0}\BZ\cdot g}^{\rm zar}$. The set $\{y\in Y\mid ag+x_{a}+y\in W\}$ is closed in $Y$ and contains $l\cdot dg$ for infinitely many $l$. If $\dim Y=1$, then $dg$ has infinite order, so this closed set is infinite and hence equals $Y$; if $\dim Y=0$, then $Y=\{0\}$ and $dg=0$. In both cases, $ag+x_{a}+l\cdot dg\in W$ for all $l\geq0$, and therefore, by (\ref{l}),
$$
(a+dl)g+x_{a+dl}\in ag+x_{a}+l\cdot dg+\Gamma_{0}\subseteq W+\Gamma_{0}=W\subseteq V
$$
for all $l\geq0$, i.e. the whole arithmetic progression $\{a+dl\}_{l\geq0}$ is contained in $R$. Consequently, up to a finite subset, $R_{S}$ is contained in the union of those arithmetic progressions $\{a+dl\}_{l\geq0}$ above which meet $R_{S}$ infinitely many times, and all of them are contained in $R$. This proves case (2).
\end{proof}

\subsection{The general case}

\noindent We now turn to the general case. In what follows, we consider uniformly the sequence $\{ng+x_{n}\}_{n\geq0}\subseteq G(K)$, where

\begin{enumerate}[label={\textbullet}]
\item In Proposition \ref{simple}, $g=0$ and $\{x_{n}\}_{n\geq0}$ is a $p$-simple sequence.

\item In Proposition \ref{recurrence}, $g$ and $\{x_{n}\}_{n\geq0}$ are as in the statement of that proposition.
\end{enumerate}

Replacing $V$ by the Zariski closure of $V\cap(\cup_{n\geq0}\{ng+x_{n}\})$ in $V$, we may assume that $V\cap(\cup_{n\geq0}\{ng+x_{n}\})$ is Zariski dense in $V$. Considering all irreducible components of $V$, we may further assume that $V$ is irreducible. Recall that $g$ and $\cup_{n\geq0}\{x_{n}\}$ are contained in a finitely generated abelian subgroup $\Gamma$ of $G(K)$. In particular, $V\cap\Gamma$ is Zariski dense in $V$.

By Theorem \ref{Hrupml}, there exist a semi-abelian subvariety $G_{1}$ of $G$, a semi-abelian variety $G_{0}$ defined over $\ol{\BF}_{p}$, a surjective homomorphism of algebraic groups $h\colon G_{1}\to G_{0}$, and a closed subvariety $X_{0}$ of $G_{0}$ defined over $\ol{\BF}_{p}$ such that $V$ is a translate of $h^{-1}(X_{0})$ in $G$. In other words, $V=a+h^{-1}(X_{0})$ for some point $a\in G(K)$. In particular, $V\subseteq a+G_{1}$. Hence
$$
\{n\in\BN\mid ng+x_{n}\in V\}\subseteq \{n\in\BN\mid ng+x_{n}\in a+G_{1}(K)\}.
$$
By Corollary \ref{coset} (note that $\{ng+x_{n}\}_{n\geq0}$ is a linear recurrence sequence by Lemma \ref{lrsbasic}(3)), the set $\{n\in\BN\mid ng+x_{n}\in a+G_{1}(K)\}$ is a finite union of arithmetic progressions. For each such progression of the form $\{dn+b\mid n\in\BN\}$, with $d,b\geq0$ fixed, we have
\begin{align*}
(dn+b)g+x_{dn+b}-a=n\cdot dg+x_{dn+b}+bg-a\in G_{1},\quad \forall n\geq0.
\end{align*}

In Proposition \ref{simple}, $g=0$, and hence $x_{dn+b}+bg-a\in G_{1}$ for all $n\geq0$. Moreover, by the simple Lemma \ref{yn} below, the sequence $\{x_{dn+b}+bg-a\}_{n\geq0}$ remains $p$-simple.

In Proposition \ref{recurrence}, $dg$ needs not belong to $G_{1}$, but we claim that some nonzero multiple of $dg$ does. Indeed, by Lemma \ref{yn} below, the sequence $\{x_{dn+b}+bg-a\}_{n\geq0}$ remains $p$-good. Then there exists a $p$-excellent polynomial $P$ such that $P(x)(x-1)$ annihilates the sequence $\{x_{dn+b}+bg-a\}_{n\geq0}$. In particular, $P(1)\neq0$. Applying $P(x)(x-1)$ to the sequence $\{n\cdot dg+x_{dn+b}+bg-a\}_{n\geq0}$, we obtain the constant sequence $P(1)\cdot dg$. Since all terms $n\cdot dg+x_{dn+b}+bg-a$ belong to $G_{1}(K)$, the element $P(1)dg$ also belongs to $G_{1}(K)$. Note that the sequence $\{dn+b\}_{n\geq0}$ is the disjoint union of the $|P(1)|$ arithmetic progressions $\{d(|P(1)|n+r)+b\}_{n\geq0}$ (for $r=0,1,\dots,|P(1)|-1$). Replacing $\{dn+b\}_{n\geq0}$ by these $|P(1)|$ arithmetic progressions, we may assume without loss of generality that $dg\in G_{1}$.

Thus, in Propositions \ref{simple} and \ref{recurrence} we may always assume that $dg\in G_{1}$, so that $x_{dn+b}+bg-a\in G_{1}$ for all $n\geq0$. Set $x'_{n}=x_{dn+b}+bg-a$. Since $h\colon G_{1}\to G_{0}$ is a homomorphism, we have
\begin{align*}
\{dn+b\mid n\in\BN, (dn+b)g+x_{dn+b}\in V\}&=\{dn+b\mid n\in\BN, n\cdot dg+x_{dn+b}+bg-a\in h^{-1}(X_{0})\}\\
&=\{dn+b\mid n\in\BN, n\cdot h(dg)+h(x'_{n})\in X_{0}\}.
\end{align*}
The fact that $\{x'_{n}\}_{n\geq0}$ is $p$-simple (resp. $p$-good) implies that $\{h(x'_{n})\}_{n\geq0}$ is also $p$-simple (resp. $p$-good). Moreover, the Zariski closure of $\BZ\cdot h(dg)=h(\BZ\cdot dg)$ has dimension at most $1$. Therefore, applying the isotrivial case of Proposition \ref{simple} (resp. \ref{recurrence}) to the sequence $\{h(x'_{n})\}_{n\geq0}\subseteq G_{0}(K)$ (resp. to the point $h(dg)\in G_{0}(K)$ and the sequence $\{h(x'_{n})\}_{n\geq0}\subseteq G_{0}(K)$), we deduce that the above set is a finite union of arithmetic progressions.
Since $\{n\in\BN\mid ng+x_{n}\in V\}$ is contained in $\{n\in\BN\mid ng+x_{n}\in a+G_{1}(K)\}$, it is the union of the above sets over the finitely many arithmetic progressions $\{dn+b\}_{n\geq0}$ considered above, hence is a finite union of arithmetic progressions. This completes the proof of Propositions \ref{simple} and \ref{recurrence}, modulo the following simple lemma.

\begin{lemma}\label{yn}
Let $\{y_{n}\}_{n\geq0}\subseteq G(K)$ be a $p$-simple (resp. $p$-good) linear recurrence sequence of points. Then for all integers $d,b\geq0$ and every point $a\in G(K)$, the sequence $\{y_{dn+b}-a\}_{n\geq0}$ is also $p$-simple (resp. $p$-good).
\end{lemma}
\begin{proof}
If $d=0$, the sequence $\{y_{dn+b}-a\}_{n\geq0}$ is constant, hence annihilated by $(x-1)$, which is $p$-good. Now assume $d>0$ and that $\{y_{n}\}_{n\geq0}$ is annihilated by a $p$-simple (resp. $p$-good) polynomial $P$. By Lemma \ref{lrsbasic}(4), $\{y_{dn+b}\}_{n\geq0}$ is annihilated by $P^{[d]}$. If $\beta$ is a root of $P^{[d]}$ whose absolute value is a rational power of $p$, then every root $\alpha$ of $P$ with $\alpha^{d}=\beta$ has absolute value a rational power of $p$, hence is a simple root of $P$; so $\beta$ is a simple root of $P^{[d]}$ by definition. Thus $P^{[d]}$ is $p$-simple. If $P$ is $p$-good, then its only possible root whose absolute value is a rational power of $p$ is $1$, so the only possible such root of $P^{[d]}$ is $1$, and $P^{[d]}$ is $p$-good. Similarly, if $P$ is $p$-excellent, then so is $P^{[d]}$.

Finally, by Lemma \ref{lrsbasic}(3), $\{y_{dn+b}-a\}_{n\geq0}$ is annihilated by $P^{[d]}$ if $P^{[d]}(1)=0$, and by $P^{[d]}(x)(x-1)$ otherwise. In the latter case, $1$ is not a root of $P^{[d]}$, so $P^{[d]}(x)(x-1)$ is still $p$-simple; and if moreover $P^{[d]}$ is $p$-good, then it is $p$-excellent, so $P^{[d]}(x)(x-1)$ is $p$-good. This proves the lemma.
\end{proof}

\section{Proof of Theorem \ref{benyuan}}\label{section5}

\noindent In this section we prove Theorem \ref{benyuan}. The strategy of the proof is entirely analogous to that of Theorem \ref{main}: we first reduce the problem to a question about a linear recurrence sequence of points (Proposition \ref{benyuan1} below), then prove Proposition \ref{benyuan1} in the isotrivial case (using the result of Moosa--Scanlon), and finally deduce the general case from the isotrivial case using a theorem of Hrushovski. The proof is divided into the following three steps.\medskip\medskip

\noindent\textbf{Step 1: Reduction to Proposition \ref{benyuan1}}\medskip

\noindent Let $G,V,\alpha,f\colon G\to G$ be as in Theorem \ref{benyuan}. For every integer $n\geq0$, write $x_{n}=f^{n}(\alpha)$. By Lemmas \ref{weil}(2) and \ref{gfp}(2), $f$ is annihilated by $P_{f}(x)(x-1)$, so $\{x_{n}\}_{n\geq0}\subseteq G(K)$ is a linear recurrence sequence of points. Moreover, the union $\cup_{n\geq0}\{x_{n}\}$ is Zariski dense in $G$, and the intersection of $V$ with $\cup_{n\geq0}\{x_{n}\}$ is Zariski dense in $V$. If Proposition \ref{benyuan1} below is true, let $d>0,b\geq0,P$ be as in the proposition. Recall that $x_{n}=f^{n}(\alpha)$, so the union $\cup_{n\geq0}\{x_{n}\}$ equals
$$
\bigcup_{i=0}^{b-1}\{x_{i}\}\bigcup\bigcup_{j=0}^{d-1}f^{j}(\bigcup_{n\geq0}\{x_{dn+b}\}).
$$
In particular, the union $\cup_{n\geq0}\{x_{dn+b}\}$ is also Zariski dense in $G$, since $\dim G\geq\dim V\geq1$ and the Zariski closure of $f^{j}(E)$ has dimension at most that of $E$ for every subset $E\subseteq G$. Write $\alpha'=f^{b}(\alpha)$ and $g=f^{d}$. Then $x_{dn+b}=g^{n}(\alpha')$, and from the above hypothesis it follows that $P(g)(g^{n}(\alpha'))=0$ for all $n\geq0$. Since $\cup_{n\geq0}\{g^{n}(\alpha')\}$ is Zariski dense in $G$, we get that $P(g)$ is identically zero. This implies that all $\mu_{i}(g)$ are rational powers of $p$. Indeed, let $g_{0}$ be the endomorphism $x\mapsto g(x)-g(0)$. By the proof of Lemma \ref{weil}, $P(g)-P(g_{0})$ is constant, so $P(g_{0})$ is a constant endomorphism, i.e. $P(g_{0})=0$. By Lemma \ref{gfp}(3), every root of $P_{g}$ is a root of $P$, and hence has absolute value equal to a rational power of $p$. By Corollary \ref{multset}(3), all $\mu_{i}(g)$ are rational powers of $p$. Since $\mu_{i}(g)=\mu_{i}(f^{d})=\mu_{i}(f)^{d}$, all $\mu_{i}(f)=\mu_{i}(g)^{1/d}$ are also rational powers of $p$, which completes the proof of Theorem \ref{benyuan} from the following Proposition \ref{benyuan1}.

\begin{proposition}\label{benyuan1}
Let $G$ be a semi-abelian variety over an algebraically closed field $K$ of characteristic $p>0$. Let $\{x_{n}\}_{n\geq0}\subseteq G(K)$ be a linear recurrence sequence of points. Let $V\subseteq G$ be an irreducible closed subset of $G$ such that $\dim V\geq1$ and $\dim {\rm Stab}_{G}(V)=0$. Suppose that the intersection of $V$ with the union $\cup_{n\geq0}\{x_{n}\}$ is Zariski dense in $V$. Then there exists a subsequence of $\{x_{n}\}_{n\geq0}$ of the form $\{x_{dn+b}\}_{n\geq0}\subseteq G(K)$, where $d>0,b\geq0$ are integers, such that this subsequence is annihilated by a monic polynomial $P$ with integer coefficients all of whose roots have absolute value equal to a rational power of $p$.
\end{proposition}

\medskip\medskip

\noindent\textbf{Step 2: The isotrivial case}\medskip

\noindent Consider now the isotrivial case of Proposition \ref{benyuan1}. That is, $G$ is defined over a finite field $\BF_{q}$. Let $F={\rm Frob}_{q}$ be the Frobenius endomorphism of $G$. Since $\{x_{n}\}_{n\geq0}$ is a linear recurrence sequence, the union $\cup_{n\geq0}\{x_{n}\}$ is contained in a finitely generated abelian subgroup $\Gamma$. By Lemma \ref{deligne}, the subgroup $\BZ[F]\cdot \Gamma$ is also finitely generated. Replacing $\Gamma$ by $\BZ[F]\cdot \Gamma$, we may assume $\Gamma$ is $F$-invariant. By Theorem \ref{MSpml}, the intersection $V\cap\Gamma$ is a finite union of sets of the form (\ref{Fnormal}). By our hypothesis, the intersection $V\cap(\cup_{n\geq0}\{x_{n}\})=(V\cap\Gamma)\cap(\cup_{n\geq0}\{x_{n}\})$ is Zariski dense in $V$. In particular, there exists such a set $S\subseteq V\cap\Gamma$ such that $S\cap(\cup_{n\geq0}\{x_{n}\})$ is Zariski dense in $V$. Write
$$
S=\left\{b+\sum_{i=1}^{k}F^{tn_{i}}(a_{i})+\gamma_{0}\mid n_{1},\dots,n_{k}\in\BN,\gamma_{0}\in \Gamma_{0}\right\}
$$
where $k\geq0,t>0$ are integers, $b,a_{1},\dots,a_{k}\in G(K)$ and $\Gamma_{0}\subseteq G(K)$ is a subgroup.

A key observation is that $\Gamma_{0}$ is finite. Indeed, since $\Gamma_{0}+S\subseteq S\subseteq V$ and $S$ is Zariski dense in $V$, we have $\Gamma_{0}+V\subseteq V$, which implies that $\Gamma_{0}$ is contained in ${\rm Stab}_{G}(V)$, which is finite by hypothesis.

Now, since $\Gamma_{0}$ is finite and $S\cap(\cup_{n\geq0}\{x_{n}\})$ is Zariski dense in $V$, there must exist $g\in\Gamma_{0}$ such that the intersection
$$
\left\{b+\sum_{i=1}^{k}F^{tn_{i}}(a_{i})+g\mid n_{1},\dots,n_{k}\in\BN\right\}\bigcap\left(\bigcup_{n\geq0}\{x_{n}\}\right)
$$
is Zariski dense in $V$. Replacing $b$ by $b+g$ and $S$ by $\{b+g+\sum_{i=1}^{k}F^{tn_{i}}(a_{i})\mid n_{1},\dots,n_{k}\in\BN\}$, we may assume $\Gamma_{0}$ is trivial.

We further enlarge $\Gamma$ to a finitely generated $F$-invariant subgroup containing $b,a_1,\dots,a_k$. Fix an isomorphism $\Gamma\cong\Gamma_{\rm tor}\oplus\BZ^{s}$. For every $n\geq0$, let $(x_{n,0},x_{n,1},\dots,x_{n,s})\in\Gamma_{\rm tor}\times\BZ^{s}$ be the coordinates of $x_{n}$. Similarly, write $(b_{0},b_{1},\dots,b_{s})\in\Gamma_{\rm tor}\times\BZ^{s}$ for the coordinates of $b$, and $(y_{n,0}^{[j]},y_{n,1}^{[j]},\dots,y_{n,s}^{[j]})\in\Gamma_{\rm tor}\times\BZ^{s}$ for the coordinates of $F^{tn}(a_{j})$, for all $n\geq0$ and $1\leq j\leq k$.

Since $S\cap(\cup_{n\geq0}\{x_{n}\})$ is Zariski dense in $V$ and $\dim V\geq1$, there are infinitely many $n\geq0$ such that $x_{n}\in S$. Moreover, $x_{n}\in S$ is equivalent to the existence of integers $n_{1},\dots,n_{k}\geq0$ such that
\begin{align}\label{benyuan-1}
x_{n,i}=b_{i}+\sum_{j=1}^{k}y_{n_{j},i}^{[j]}
\end{align}
for every $0\leq i\leq s$.

Let $P$ be a monic polynomial with integer coefficients annihilating $\{x_{n}\}_{n\geq0}$. By Lemmas \ref{lrsbasic}(1)(6) and \ref{deligne}, we may write, for all sufficiently large $n$,
\begin{align*}
x_{n,i}=P_{1,i}(n)\alpha_{1}^{n}+\dots+P_{m,i}(n)\alpha_{m}^{n},\quad\text{for all }1\leq i\leq s
\end{align*}
and
\begin{align*}
y_{n,i}^{[j]}=Q_{1,i}^{[j]}\gamma_{1}^{n}+\dots+Q_{m',i}^{[j]}\gamma_{m'}^{n},\quad\text{for all }1\leq i\leq s
\end{align*}
where $\alpha_{1},\dots,\alpha_{m}$ are the distinct nonzero roots of $P$, the $P_{*,i}$ are polynomials, and the $Q_{*,i}^{[j]}$ and the $\gamma_{1},\dots,\gamma_{m'}$ are complex numbers. Moreover, the absolute value of each $\gamma_{1},\dots,\gamma_{m'}$ is a positive rational power of $p$; in particular, none of them is a root of unity. Then for $n$ sufficiently large, (\ref{benyuan-1}) with $1\leq i\leq s$ is equivalent to
\begin{align}\label{benyuan-2}
P_{1,i}(n)\alpha_{1}^{n}+\dots+P_{m,i}(n)\alpha_{m}^{n}=b_{i}+\sum_{j=1}^{k}\left(Q_{1,i}^{[j]}\gamma_{1}^{n_{j}}+\dots+Q_{m',i}^{[j]}\gamma_{m'}^{n_{j}}\right),\quad\forall 1\leq i\leq s.
\end{align}
Assume without loss of generality that none of the absolute values of $\alpha_{1},\dots,\alpha_{m_{0}}$ is a rational power of $p$, while those of $\alpha_{m_{0}+1},\dots,\alpha_{m}$ all are. Then by Proposition \ref{laurent1} (applied with $\Lambda=p^{\BQ}$, where $I_{0}$ consists of the terms in the variable $n$, including $b_{i}$, and $I_{j}$ consists of the terms in the variable $n_{j}$), for $n$ sufficiently large, if $x_{n}\in S$, then (\ref{benyuan-2}) implies that
\begin{align}\label{benyuan-3}
P_{1,i}(n)\alpha_{1}^{n}+\dots+P_{m_{0},i}(n)\alpha_{m_{0}}^{n}=0,\quad\forall 1\leq i\leq s.
\end{align}

By Theorem \ref{sml0}, the set of all $n$ satisfying (\ref{benyuan-3}) is a finite union of arithmetic progressions, and by our hypothesis this union is infinite. Consequently, (\ref{benyuan-3}) holds on an infinite arithmetic progression $\{dl+b\}_{l\geq0}$ with $d>0$. Replacing $b$ by $b+dN$ for a large integer $N$, we may assume that the above expansions of the $x_{n,i}$ hold for all $n\geq b$, and that the sequence $\{x_{dl+b,0}\}_{l\geq0}$ in the finite group $\Gamma_{\rm tor}$ is periodic (see Lemma \ref{lrsbasic}(5)), say with period $e\geq1$. In particular, for each $n$ in that arithmetic progression, we have
\begin{align*}
x_{n,i}=P_{m_{0}+1,i}(n)\alpha_{m_{0}+1}^{n}+\dots+P_{m,i}(n)\alpha_{m}^{n},\quad\forall 1\leq i\leq s.
\end{align*}
Fix $1\leq i\leq s$ and consider the integer sequence $u^{(i)}\colonequals\{x_{dl+b,i}\}_{l\geq0}$. By Lemma \ref{lrsbasic}(1)(4), $u^{(i)}$ is annihilated by the monic polynomial $P^{[d]}\in\BZ[x]$. Let $R_{i}\in\BQ[x]$ be the monic generator of the ideal of polynomials in $\BQ[x]$ annihilating $u^{(i)}$. Since $R_{i}$ divides $P^{[d]}$, we have $R_{i}\in\BZ[x]$ by Gauss's lemma. On the other hand, since the condition that a polynomial annihilates $u^{(i)}$ is a system of linear equations with rational coefficients in the coefficients of the polynomial, $R_{i}$ is also the monic generator of the ideal of polynomials in $\CC[x]$ annihilating $u^{(i)}$. As
$$
x_{dl+b,i}=\sum_{r=m_{0}+1}^{m}P_{r,i}(dl+b)\alpha_{r}^{b}\cdot(\alpha_{r}^{d})^{l}\quad\text{for all }l\geq0,
$$
every root of $R_{i}$ belongs to $\{\alpha_{r}^{d}\mid m_{0}<r\leq m\}$, and hence has absolute value equal to a rational power of $p$. Let $R$ be the least common multiple of $R_{1},\dots,R_{s}$ in $\BQ[x]$, which is monic and divides $P^{[d]}$, hence lies in $\BZ[x]$. Then $(x^{e}-1)R$ annihilates every coordinate of $\{x_{dl+b}\}_{l\geq0}$, and hence $\{x_{dl+b}\}_{l\geq0}$ itself. Since all roots of $(x^{e}-1)R$ have absolute values equal to rational powers of $p$, this proves Proposition \ref{benyuan1} in the isotrivial case.
\medskip\medskip

\noindent\textbf{Step 3: The general case}\medskip

\noindent Finally, we deduce the general case of Proposition \ref{benyuan1} from the isotrivial case. As before, all $x_{n}$ are contained in a finitely generated abelian group $\Gamma\subseteq G(K)$. By our hypothesis, $V\cap\Gamma\supset V\cap(\cup_{n\geq0}\{x_{n}\})$ is Zariski dense in $V$. By Theorem \ref{Hrupml}, there exist a semi-abelian subvariety $G_{1}$ of $G$, a semi-abelian variety $G_{0}$ defined over $\ol{\BF}_{p}$, a surjective homomorphism of algebraic groups $h\colon G_{1}\to G_{0}$, and a closed subvariety $X_{0}$ of $G_{0}$ defined over $\ol{\BF}_{p}$ such that $V$ is a translate of $h^{-1}(X_{0})$ in $G$. In other words, $V=a+h^{-1}(X_{0})$ for some point $a\in G(K)$. Note that if a monic polynomial $P$ with integer coefficients annihilates a sequence of the form $\{x_{dn+b}-a\}_{n\geq0}$, then the polynomial $P(x)(x-1)$ annihilates the subsequence $\{x_{dn+b}\}_{n\geq0}$ (Lemma \ref{lrsbasic}(3)). Since $1=p^{0}$ is a rational power of $p$, replacing $\{x_{n}\}_{n\geq0}$ by $\{x_{n}-a\}_{n\geq0}$ and $V$ by $V-a$, we may assume without loss of generality that $a=0$. In particular, $V=h^{-1}(X_{0})\subseteq G_{1}$.

By Corollary \ref{coset}, the set $\{n\in\BN\mid x_{n}\in G_{1}\}$ is a finite union of arithmetic progressions. Since $V\cap(\cup_{n\geq0}\{x_{n}\})\subseteq G_{1}\cap(\cup_{n\geq0}\{x_{n}\})$ is Zariski dense in $V$ and $\dim V\geq1$, there exists an arithmetic progression $\{d_{1}n+b_{1}\}_{n\geq0}$ such that $x_{d_{1}n+b_{1}}\in G_{1}$ for all $n\geq0$ and the intersection $V\cap(\cup_{n\geq0}\{x_{d_{1}n+b_{1}}\})$ is Zariski dense in $V$.

Now consider the images $X_{0}=h(V)$ and $\{h(x_{d_{1}n+b_{1}})\}_{n\geq0}$. Since $h$ is a surjective homomorphism, $\{h(x_{d_{1}n+b_{1}})\}_{n\geq0}$ is a linear recurrence sequence of points and the intersection $X_{0}\cap(\cup_{n\geq0}\{h(x_{d_{1}n+b_{1}})\})\subseteq h(V\cap(\cup_{n\geq0}\{x_{d_{1}n+b_{1}}\}))$ is Zariski dense in $X_{0}$. Moreover, if $g_{0}\in G_{0}$ such that $g_{0}+X_{0}=X_{0}$, then for every $g_{1}\in h^{-1}(g_{0})\subseteq G_{1}$, we have $g_{1}+V=V$. Since $\dim {\rm Stab}_{G}(V)=0$, $h$ must be finite, and $\dim {\rm Stab}_{G_{0}}(X_{0})=0$; moreover, $X_{0}$ is irreducible and $\dim X_{0}=\dim V\geq1$. For $X_{0}\subseteq G_{0}$ and the sequence $\{h(x_{d_{1}n+b_{1}})\}_{n\geq0}$, applying the isotrivial case of Proposition \ref{benyuan1} (proved in Step 2), there exists a subsequence of $\{h(x_{d_{1}n+b_{1}})\}_{n\geq0}$ of the form $\{h(x_{dn+b})\}_{n\geq0}$ that is annihilated by a polynomial $Q$ all of whose roots have absolute value equal to a rational power of $p$. Write $y_{n}=x_{dn+b}$. Since $h$ is a homomorphism, $Q\cdot y_{n}$ (see Definition \ref{lrs}) belongs to ${\rm ker}(h)$ for all $n\geq0$. Since ${\rm ker}(h)$ is finite and $\{Q\cdot y_{n}\}_{n\geq0}$ is also a linear recurrence sequence, it is eventually periodic by Lemma \ref{lrsbasic}(5). Replacing $b$ by $b+dN_{1}$ for a suitable integer $N_{1}\geq0$, we may assume that it is periodic. In particular, it is annihilated by the polynomial $x^{m}-1$, where $m>0$ is a period of the sequence $\{Q\cdot y_{n}\}_{n\geq0}$. Thus $\{y_{n}=x_{dn+b}\}_{n\geq0}$ is annihilated by the polynomial $P(x)=Q(x)(x^{m}-1)$, which concludes the proof of Proposition \ref{benyuan1}.

\section{Appendix: a magical return set by combining the mechanisms in \S\ref{fanli}}

In this section we provide an example of the $p$DML problem with return set $\{p^a+p^{p^a}\mid a\in\mathbb{N}\}$ by combining the mechanisms in \S\ref{fanli}, which negatively answers \cite[Question 5.9]{arXiv2504.01563v2}. It is a very clever combination of translations of tori with Drinfeld modules.

We let the base field $K=\overline{\mathbb{F}_p(t)}$ and assume $p>2$.

\begin{theorem}\label{shenmi}
Write the coordinates of $\mathbb{A}^7$ as $(x_0,x_1,x_2,y_0,y_1,z_0,z_1)$ and consider the split endomorphism $f$ given by
$$
f(x_0,x_1,x_2,y_0,y_1,z_0,z_1)=(tx_0,(t+1)x_1,(t+2)x_2,y_0^p,y_1^p+y_1,z_0^p,z_1^p+z_1).
$$
Let the starting point $\alpha=(1,1,1,t,t,t^2,t^2)$. Then there exists a closed subset $V\subseteq\mathbb{A}^7$ such that the return set $\{n\in\mathbb{N}\mid f^n(\alpha)\in V\}=\{p^a+p^{p^a}\mid a\in\mathbb{N}\}$.
\end{theorem}

\begin{proof}
We first fix some notations. Write
$$
A=x_1-x_0-1,\quad B=x_0,\quad C=y_1-y_0-t,\quad E=\frac{1}{2}\left(C^2-(z_1-z_0-t^2)\right).
$$
Let $V\subseteq\mathbb{A}^7$ be the closed subset defined by the equations
$$
x_2-2x_1+x_0=2\quad\text{and}\quad (E-B)^2-A(E-B)(C-A)+B(C-A)^2=0.
$$
The second equation is the resultant of quadratic polynomials
$$
P(w)=w^2-Aw+B\quad\text{and}\quad Q(w)=w^2-Cw+E.
$$

In order to describe the orbit of $\alpha$, we write $F=\mathrm{Frob}_p$ and regard it as an element of $\mathrm{End}_K(\mathbb{G}_a)$. Then for every $n\geq0$, we have
$$
f^n(\alpha)=\left(t^n,(t+1)^n,(t+2)^n,F^n(t),(F+1)^n(t),F^n(t^2),(F+1)^n(t^2)\right).
$$

Let us compute the set $\{n\in\mathbb{N}\mid f^n(\alpha)\in V\}$. We can see that the requirement of the first equation means that $n=p^a+p^b$ for some $a,b\geq0$. With this notation, we have
$$
(F+1)^n(t)=F^n(t)+F^{p^a}(t)+F^{p^b}(t)+t
$$
and a similar equation for $t^2$.

For the coefficients of $f^n(\alpha)$, the two roots of $P(w)=w^2-Aw+B$ are $t^{p^a}$ and $t^{p^b}$ while the two roots of $Q(w)=w^2-Cw+E$ are $F^{p^a}(t)=t^{p^{p^a}}$ and $F^{p^b}(t)=t^{p^{p^b}}$. Hence the second resultant equation means that the multiple-sets $\{a,b\}$ and $\{p^a,p^b\}$ admits a common element. Therefore, the return set $\{n\in\mathbb{N}\mid f^n(\alpha)\in V\}=\{p^a+p^{p^a}\mid a\in\mathbb{N}\}$.
\end{proof}

\begin{remark}
By using a similar construction, one can generalize Theorem \ref{shenmi} to get return sets of the form
$$
\left\{\sum\limits_{i=1}^d p^{a_i}\bigg|\ a_1\in\mathbb{N},\ a_{i+1}=p^{a_i},\ \forall i\in\{1,\dots,d-1\}\right\}
$$
when the characteristic $p>d$. We leave this to the interested readers.
\end{remark}

\section*{Statement on AI use}

We obtained the main results of this work (except Theorem \ref{shenmi} in the appendix) in January 2026. Due to the complexity of writing out the proofs and our work on other research problems, the initial draft, written entirely by the authors, remained incomplete for some time. As AI tools subsequently became more widely used, we employed them to fill in missing details, improve the organization of the material (particularly in subsections \S\ref{subsec:endo} and \S\ref{subsec:lrs}), correct minor errors, and refine the language and grammar. The authors have carefully reviewed all AI-generated content and take full responsibility for the correctness of the article. 

The striking Theorem \ref{shenmi} was learned from GPT-6.2 Astra.

\section*{Acknowledgements}

We thank Aoyang Zheng for sending the authors' prompt to his GPT Pro to gain Theorem \ref{shenmi} and checking the first draft of this article. We are grateful to professors Junyi Xie and Xinyi Yuan for their constant support through the past few years.

This work is supported by the National Natural Science Foundation of China Grants No. 12271007, No. 12250004, and No. 12321001.

\bibliographystyle{alpha}
\bibliography{pdml}

\

\noindent \small{\it Address: School of Mathematical Sciences, Peking University, Beijing 100871, China}

\noindent \small{\it Email: gaoguoquan@pku.edu.cn}

\

\noindent \small{\it Address: Beijing International Center for Mathematical Research, Peking University, Beijing 100871, China}

\noindent \small{\it Email: ys-yx@pku.edu.cn}

\end{spacing}
\end{document}